\documentclass[3p]{elsarticle}

\usepackage{amssymb,amsthm,braket,mathtools,enumerate,hyperref}
\usepackage{thmtools}
\usepackage{thm-restate}
\usepackage[capitalise]{cleveref}

\biboptions{sort}

\providecommand{\abs}[1]{\left\vert #1 \right\vert}
\providecommand{\norm}[1]{\left\Vert #1 \right\Vert}

\providecommand{\pt}[1]{\left( #1 \right)}
\providecommand{\spt}[1]{\left[ #1 \right]}
\renewcommand{\set}[1]{\left\{ #1 \right\}}

\providecommand{\dist}{\mathrm{dist}}
\providecommand{\RR}{\mathbb R}
\providecommand{\NN}{\mathbb N}
\providecommand{\D}{\,\mathrm d}
\providecommand{\supp}{\mathrm{supp}\,}
\providecommand{\sublim}{\operatornamewithlimits{\longrightarrow}}
\renewcommand{\epsilon}{\varepsilon}
	
\newtheorem{theorem}{Theorem}
\newtheorem{proposition}{Proposition}
\newtheorem{lemma}{Lemma}

\newdefinition{remark}{Remark}
\newtheorem*{claim}{Claim}
	
\newtheorem{thmx}{Theorem}

\newtheorem{corx}[thmx]{Corollary}

\Crefname{thmx}{Theorem}{Theorems}
\Crefname{corx}{Corollary}{Corollaries}
\Crefname{corollary}{Corollary}{Corollaries}
\Crefname{lemma}{Lemma}{Lemmas}
\Crefname{theorem}{Theorem}{Theorems}
\Crefname{proposition}{Proposition}{Propositions}
\Crefname{enumi}{}{}
\Crefname{appendix}{}{}

\makeatletter
\def\ps@pprintTitle{%
  \let\@oddhead\@empty
  \let\@evenhead\@empty
  \def\@oddfoot{\hfil\thepage\hfil}%
  \let\@evenfoot\@oddfoot}
\makeatother

\begin{document}
	
\begin{frontmatter}
\title{Extremals for Hardy-Sobolev type inequalities with monomial weights}
\author{Hern{\'a}n Castro}
\address{Instituto de Matem{\'a}tica y F{\'i}sica, Universidad de Talca, Casilla 747, Talca, Chile}
\ead{hcastro@inst-mat.utalca.cl}
\ead[url]{http://inst-mat.utalca.cl/~hcastro}
\journal{J. Math. Anal. Appl. }
\date{June 24, 2020}

\begin{abstract}	
In this article we study the existence and non-existence of extremals for the following family of Hardy-Sobolev inequalities 
\[
\pt{\int_{(\RR_+)^k\times\RR^{N-k}}\abs{x^B u}^{q}}^{\frac{1}{q}}\leq C\pt{\int_{(\RR_+)^k\times\RR^{N-k}}\abs{x^A \nabla u}^{p}}^{\frac{1}{p}},
\]
which holds for suitable values of \(A,~B\in\RR^N\), \(q>p>1\). Here the quantity \(x^A\) (respectively \(x^B\)) denotes the monomial weight defined as
\[
x^A=\abs{x_1}^{a_1}\cdot\ldots\cdot \abs{x_k}^{a_k}\quad \text{(respectively } x^B=\abs{x_1}^{b_1}\cdot\ldots\cdot \abs{x_k}^{b_k}\text{)}.
\]
\end{abstract}

\end{frontmatter}

\noindent\textbf{Note added in December 2026.} This is the accepted manuscript of the article published in \emph{J. Math. Anal. Appl.} 494 (2021), 124645, \url{https://doi.org/10.1016/j.jmaa.2020.124645}, followed by a corrigendum and addendum that starts on page~\pageref{corrigendum}. \Cref{thm1} and the assertion ``(and extremals do exist)'' in \cref{thm2} are not correct as stated when \(k\geq2\). The text of the article has not been modified.

\section{Introduction}

For given integers \(N\geq3\), \(1\leq k\leq N\), and a real value \(p\geq 1\), we showed in \cite{Cas2016-2} the validity of the following family of Hardy-Sobolev inequalities for functions \(u\in C^\infty_c((\RR_+)^k\times\RR^{N-k})\)
\begin{equation}\label{HS-type-ineq}
\pt{\int_{(\RR_+)^k\times\RR^{N-k}}\abs{x^Bu}^{q}\D x}^{\frac{1}{q}}\leq C\pt{\int_{(\RR_+)^k\times\RR^{N-k}}\abs{x^A\nabla u}^{p}\D x}^{\frac{1}{p}},
\end{equation}
where \(A,B\in\RR^N\) are vectors of the form  \(A=(a_1,\ldots,a_k,0),~B=(b_1,\ldots,b_k,0)\in(\RR_+)^k\times\RR^{N-k}\). If we define \(a:=a_1+\ldots+a_k\) and \(b:=b_1+\ldots+b_k\) then the exponent \(q\) is given by
\begin{equation}\label{crit-exp}
q:=q_{A,B}=\frac{Np}{N-p(1+b-a)},
\end{equation}
and the quantity \(x^A\) (resp. \(x^B\)) is the monomial weight defined as
\[
x^A = x_1^{a_1}\cdot\ldots\cdot x_k^{a_k},\quad\text{(resp. } x^B=x_1^{b_1}\cdot\ldots\cdot x_k^{b_k}\text{).}
\]

For \eqref{HS-type-ineq} to be valid one requires that the vectors \(A\) and \(B\) satisfy the following conditions
\begin{equation}\label{ab-rest}
\left\{
\begin{aligned}
a_i>0 &\text{ for all } i=1,\ldots, k,\\
0\leq a_i-b_i\leq 1 &\text{ for all } i=1,\ldots, k,\\
\frac{1}{q}a_i+\pt{1-\frac{1}{p}}b_i>0 &\text{ for all } i=1,\ldots, k,\\
1-\frac{N}p<a-b\leq 1.\\
\end{aligned}
\right.
\end{equation}

Having proved inequality \eqref{HS-type-ineq} it is natural to look for the best possible constant \(C\), and whether extremals for such constant exist or not. In order to properly set up the problem, we consider from now on
\[
\Omega:=(\RR+)^k\times\RR^{N-k}
\]
and the space \(D^{1,p,A}(\Omega)\) as the completion of \(C^\infty_c(\Omega)\) under the norm
\[
\norm{u}_{1,p,A}:=\pt{\int_{\Omega}\abs{x^A\nabla u}^{p}\D x}^{\frac{1}{p}},
\]
and let us define
\begin{equation}\label{best-const}
S_{p,A,B}(\Omega)=\inf\set{I_{p,A}(u): u\in D^{1,p,A}(\Omega),~\int_{\Omega}\abs{x^Bu}^{q}\D x=1},
\end{equation}
where
\[
I_{p,A}(u)=\int_{\Omega}\abs{x^A\nabla u}^{p}\D x.
\]
With the above definitions, the question at hand is to try to evaluate \(S_{p,A,B}(\Omega)\) and to determine whether we can find \(u\in D^{1,p,A}(\Omega)\) such that \(S_{p,A,B}(\Omega)=I_{p,A}(u)\) satisfying \(\int_{\Omega}\abs{x^Bu}^{q}\D x=1\) or not.

The study of inequalities with monomial weights like \eqref{HS-type-ineq} is, to our knowledge, quite recent and as a consequence there are not so many results that one can cite. For instance one has the result of Cabr{\'e} and Ros-Oton \cite{CR-O2013-2} where \eqref{HS-type-ineq} was initially obtained for any \(A\in\RR^N\) with \(a_i\geq 0\) and a particular \(B\) satisfying \eqref{ab-rest}, more precisely when \(Bq=Ap\). The proof of Cabr{\'e} and Ros-Oton gives, along with the inequality, the best possible constant and a complete characterization of the extremals. In some heuristic fashion, the choice of \(Bq=Ap\) allows them to treat their case of \eqref{HS-type-ineq} as the classical Sobolev inequality, but in dimension \(D=N+a\) where one knows the best constant and the extremals (\(D\) is not necessarily an integer, and hence the difficulty of the problem in general). This device of ``going to a higher dimension'' no longer works for general \(B\) satisfying \eqref{ab-rest} and therefore a different approach must be taken.

If we take a slightly different road, we have the great avenue which are the Caffarelli-Kohn-Nirenberg \cite{CKN1984} family of inequalities
\begin{equation}\label{ckn-ineq}
\pt{\int_{\RR^N}\abs{\abs{x}^bu}^{q}\D x}^{\frac{1}{q}}\leq C\pt{\int_{\RR^N}\abs{\abs{x}^a\nabla u}^{p}\D x}^{\frac{1}{p}},
\end{equation}
which served as motivation to obtain \eqref{HS-type-ineq}. There is a vast variety of works analyzing different aspects of \eqref{ckn-ineq}, and in particular the subject of best constants and extremals has been widely studied in the past. For instance, let us begin by mentioning the case \(a=b=0\), which corresponds to the classical Sobolev-Gagliardo-Nirenberg inequality. After the works of Aubin \cite{Aubin1976} and Talenti \cite{Talenti1976} we completely understand the best constant and we also have a complete characterization of the extremals. The case \(a=0\) and \(b=1\) corresponds to a version of Hardy's inequality, for which we have a complete understanding of the best constant, and we know that extremals do not exist. What happens in between, that is for general \(0\leq a-b \leq 1\), is quite interesting as several different situations may occur. To focus the discussion, let us consider only the case \(p=2\) and a handful of known results.

\begin{itemize}
	\item If \(a=0\) and \(0<b<1\), Lieb \cite{Lieb1983} obtained a full characterization of the extremals (and \emph{a fortiori} the best constant is also obtained).
	
	\item If \(-\frac{N}p<a\leq 0\) and \(0\leq a-b<1\), Chou and Chu \cite{ChCh1993} also obtained a full characterization of the extremals, and when \(a-b=1\) they showed that no extremal exist.
	
	\item If \(0<a<1\) and \(b=0\), Caldiroli and Musina \cite{CaMu1999} proved the existence of extremals, without characterizing them.
	
	\item If \(a>0\) and \(0<a-b<1\), Catrina and Wang \cite{CaWa2001} showed that extremals do exist. Moreover, despite the radial symmetry of the Euler-Lagrange equation associated to \eqref{ckn-ineq}, which might lead us to think that extremals could be radially symmetric, the authors show that there is a subset of parameters where extremals are not radially symmetric, producing a symmetry breaking phenomenon. This observation tells us that finding a characterization of such extremals could be a rather difficult task.
	
	Additionally they show that if \(a=b\) (here \(q\) becomes the Sobolev exponent \(q=\frac{Np}{N-p}\)) or if \(a=b+1\) (here \(q\) becomes the Hardy exponent \(q=p\)) then there are no extremals, but they do find the best constant in each case.
\end{itemize}

As the above list of results shows, even in the ``linear'' case of \eqref{ckn-ineq} (\(p=2\)) one encounters that the choice of the parameters \(a,b\) affects the question of existence of extremals. When \(p\neq 2\), more difficulties arise, we refer the interested reader to \citep{CaMu2013,Horiuchi1997} and the references therein.

If we take another road and look at another related family of inequalities, we may find ourselves in the road of the so called Hardy-Sobolev-Maz'ya inequalities \cite[Corollary 2.2 on p. 139]{Mazya2011}
\begin{equation}\label{hsm-ineq}
\pt{\int_{\RR^k}\int_{\RR^{N-k}}\abs{\abs{y}^bu}^{q}\D y\D z}^{\frac{1}{q}}\leq C\pt{\int_{\RR^k}\int_{\RR^{N-k}}\abs{\abs{y}^a\nabla u}^{p}\D y\D z}^{\frac{1}{p}},
\end{equation}
for \(k=1,\ldots, N\). This road has fewer ``highlights'' than the Caffarelli-Kohn-Nirenberg avenue, yet there are some interesting known things which may help us understand what difficulties we could encounter in our study of \eqref{HS-type-ineq}.
\begin{itemize}
	\item Badiale and Tarantello \cite{BaTa2002} showed the existence of extremals when \(1\leq k\leq N\), \(a=0\) and when \(b\) makes \(q\) different from \(p\) (so that in some sense the inequality is not a version of Hardy's inequality) 
	
	\item Mancini, Fabri and Sandeep \cite{MaFaSa2006} classified all positive solutions in \(D^{1,2}\) of
	\[
	-\Delta u=\frac{u^{\frac{N}{N-2}}}{\abs{y}}\quad\text{for }(y,z)\in \RR^k\times\RR^{N-k}
	\]
	for \(k\geq 2\), \(N\geq 3\). This in turn gives a classification of the extremals for \eqref{hsm-ineq} when \(a=0\) and a particular \(b<0\). Apparently, their technique only works for this particular \(b<0\) and cannot be extended to the full range of possible \(b\)'s. 
	
	\item Gazzini and Musina \cite{GaMu2009} studied the existence of extremals for \eqref{hsm-ineq} in more generality. Among other things they show that if \(\max\set{p,\frac{p(N-k)}{N+p(1+a)}}<q<\frac{Np}{N-p}\) then extremals exist. The assumption over \(q\) is, in some sense, to avoid being in cases that are somehow equivalent to Hardy's inequality \(q=p\) and also the case \(a=b\) where one has to deal with the Sobolev exponent \(q=\frac{Np}{N-p}\).
	
	They also address the case \(q=\frac{Np}{N-p}\) showing that extremals may or may not exist depending on \(a\) and \(k\). For example, when \(p=2\) the authors show that in the case \(k=1\) and \(N\geq 4\), the best constant is achieved if and only if \(0<a<1\), and that if \(N=3\), then the best constant is not achieved if \(a\geq \frac12\). Here we see that the dimension might also play a role in the existence/non-existence problem.
\end{itemize}

The above results lead us to think that perhaps a good case to start this research might occur when \(a_i>0\) so that \eqref{HS-type-ineq} resembles \eqref{ckn-ineq} and \eqref{hsm-ineq} in the case \(a>0\), and we leave the remaining cases for future work.

Taking as inspiration the above discussion, one might think that there could be three scenarios: 
\begin{itemize}
	\item \(p<q<\frac{Np}{N-p}\): Here we expect everything to go reasonably well, in the sense that extremals will probably exist for any \(A,~B\) in the parameter region.
	
	\item \(q=\frac{Np}{N-p}\): When the critical exponent for \eqref{HS-type-ineq} coincides with the Sobolev exponent, it seems that the question of existence of extremals relies on the parameter \(A\), as extremals may or may not exist.
	
	\item \(q=p\): This occurs when \(a=b+1\) which resembles Hardy's inequality, thus we might expect that extremals never exist. 
\end{itemize}
With the above in consideration, the following are the main results of this work.

\begin{theorem}\label{thm1}
Suppose \(p>1\), \(A,B\in \RR^N\) satisfy \eqref{ab-rest} and \(q\) is given by \eqref{crit-exp}. If
\begin{enumerate}[(i)]
	\item\label{thm2i} either \(p<q<\frac{Np}{N-p}\), or
	\item\label{thm2ii} \(q=\frac{Np}{N-p}\) and \(S_{p,A,A}(\Omega)<S_{p,0,0}(\Omega)\).
\end{enumerate}
then \(S_{p,A,B}(\Omega)\) is attained in \(D^{1,p,A}(\Omega)\).
\end{theorem}

\begin{remark}
Observe that if we denote \(S_p(U)\) as the best constant for Sobolev inequality in \(U\subseteq\RR^N\), that is
\[
S_p(U)=\inf\set{\int_{U}\abs{\nabla u}^{p}\D x: u\in D^{1,p}(U),~\int_{U}\abs{u}^{\frac{Np}{N-p}}\D x=1},
\]
then in fact \(S_p(U)=S_p(\RR^N)=S_p\), and as a consequence of this we also have
\[
S_{p,0,0}(\Omega)=S_p.
\]
\end{remark}

This theorem guarantees that extremals always exists if we are away from the two borderline cases previously mentioned. In addition, we include the condition \(S_{p,A,A}(\Omega)<S_p\) that needs to be fulfilled in order to have the existence of extremals if \(q\) coincides with the Sobolev exponent (which only occurs if \(A=B\), hence the notation \(S_{p,A,A}(\Omega)\)). As the discussion preceding the theorem, the existence of extremals in the case \(q=\frac{Np}{N-p}\) is not always guaranteed, and hence the condition \(S_{p,A,A}<S_{p}\) may or may not be satisfied depending on how the parameters of the problem are: the value of \(p\), the vector \(A\), and the dimension \(N\). We have the following result concerning this situation

\begin{theorem}\label{thm2}
Suppose \(p=2\) and let \(A\in\RR^N\).
\begin{enumerate}[(i)]
	\item If \(\sum_{i=1}^k a_i(1-a_i)>0\) and \(N\geq 4\), then \(S_{2,A,A}(\Omega)<S_2\) (and extremals do exist).
	\item If \(A\) is such that \(a_i\geq 1\) for all \(i\in\set{1,\ldots,k}\) then
	\[
	S_{2,A,A}(\Omega)=S_2.
	\]
	and extremals do no exist.
\end{enumerate} 
\end{theorem}

\begin{remark}\label{rem-mixtures}
A few remarks are in order. 
\begin{itemize}
	\item \cref{thm2} does not cover the situation for general \(1<p<N\). This is a limitation of the technique used to estimate \(S_{2,A,A}(\Omega)\) which relies on the Hilbert spaces structure of \(D^{1,2,A}(\Omega)\).
	
	\item  Notice that the condition \(\sum_{i=1}^k a_i(1-a_i)>0\) is impossible if \(a_i\geq1\) for all \(i\), and that is trivially satisfied if \(0<a_i<1\) for all \(i\). However, there could be mixtures of the two cases, namely some of the \(a_i\)'s could be greater than or equal to 1 provided there is at least one \(0<a_{i_0}<1\) ``compensating'' the negative part of the sum
	\[
	0<\sum_{i=1}^k a_i(1-a_i)=\underbrace{\sum_{0<a_i<1} a_i(1-a_i)}_{>0}+\underbrace{\sum_{a_i\geq 1} a_i(1-a_i)}_{\leq 0}.
	\]
	If we compare this to one of the results from \cite{GaMu2009} regarding \eqref{hsm-ineq}, where existence of extremals occurs if and only if \(0<a<1\), we see that the dependence on a vector of parameters \(A\in\RR^N\) rather than a single parameter \(a\in\RR\) introduces and additional level of difficulty, as these ``mixtures'' may occur.
	
	\item If \(N=3\), \(k=1\) and \(a_1\geq \frac12\) then there are no extremals. This follows from a result in \cite[Section 6]{MaSa2008} (see also \cite[Proposition A.10]{GaMu2009}). We do not have an answer for the cases \(k=2\) or \(k=3\).
	
	\item We proved that \(S_{2,A,A}(\Omega)=S_2\) and the nonexistence of extremals only if all the \(a_i\)'s are greater than \(1\). However it seems that the correct condition to rule out the existence of extremals is (at least if \(N\geq 4\))
	\[
	\sum_{i=1}^ka_i(1-a_i)\leq 0,
	\]
	however we were not able to establish the result in this generality. In this general set-up the aforementioned ``mixtures'' create a difficulty we were unable to solve.
\end{itemize}

\end{remark}

Finally, in the case \(q=p\), that is when we are in a scenario that resembles Hardy's inequality, we have the following: if \(\set{e_i}_{i=1}^N\) denotes the canonical basis of \(\RR^N\) then

\begin{theorem}\label{thm3}
If \(A,B\) satisfy \eqref{ab-rest} with \(a=b+1\) then
\begin{equation}\label{thm3-esti}
S_{p,A,B}(\Omega)\geq \prod_{i=1}^N\abs{1-a_i-\frac1p}^{(a_i-b_i)p},
\end{equation}
provided \(a_i\neq 1-\frac1p\) for the \(i\)'s where \(b_i\neq a_i\).
	
In particular, if \(a_{i_0}\neq 1-\frac1p\) and \(B=A-e_{i_0}\) for some \(i_0\in\set{1,\ldots,k}\) then 
\[
S_{p,A,A-e_{i_0}}(\Omega)=\abs{1-a_{i_0}-\frac1p}^p,
\]
and it is not achieved.
\end{theorem}

\begin{remark}
As the reader can see, we do not have a precise value of the best constant, nor an answer to the existence of extremals for general \(A,B\) satisfying \eqref{ab-rest} with \(a-b=1\). Having a better understanding of this situation remains as an open problem, even in the ``linear'' case \(p=2\).
\end{remark}

The rest of this paper is devoted to the proof of the above theorems. To do so, in \cref{s:nota} we introduce some of the notation used throughout this work as well as some preliminary results, in \cref{s:exis} we address the proof of \cref{thm1}, then we say a few more words on what happens when \(q=\frac{Np}{N-p}\) and we prove \cref{thm2} in \cref{s:sob}. Finally the proof of \cref{thm3} is given in \cref{s:har}

\section{Notation and preliminaries}\label{s:nota}

As it is rather standard, we will denote by \(B(x,R)\) the (open) Euclidean ball in \(\RR^N\) centered at \(x\in\RR^N\) with radius \(R>0\), and when the center is \(x=0\) we denote \(B_R=B(0,R)\). Also, for \(0\leq r<R\leq \infty\) use the notation \((r,R)^m\) to denote an open cube in \(\RR^m\). For \(x\in\RR^m\), the quantity \(\abs{x}\) will denote the Euclidean norm of \(x\) (usually \(m=k\), \(m=N-k\) or \(m=N\)). If \(E\subseteq\RR^N\) is measurable, then \(\abs{E}\) will denote its (Lebesgue) measure.

For \(p\geq 1\), \(A\in\RR^N\), and \(U\subseteq \RR^N\) open we will consider the spaces
\[
L^{p,A}(U)=\set{u\in L^1_{loc}(U):\int_{\Omega}\abs{x^Au}^p<\infty}
\]
equipped with the norm
\[
\norm{u}_{p,A,U}=\pt{\int_{U}\abs{x^Au}^p}^{\frac1p}.
\]
We also define the semi-norm
\[
\norm{u}_{1,p,A,U}=\norm{\nabla u}_{p,A,U},
\]
and for \(A\in\RR^N\) we define the space
\[
D^{1,p,A}(U)=\overline{C^\infty_c(U)}^{\norm{\cdot}_{1,p,A,U}}.
\]
Observe that if \(A=0\) then \(L^{p,0}(U)=L^p(U)\) is the classical Lebesgue space equipped with its usual norm \(\norm{\cdot}_{p}=\norm{\cdot}_{p,0}\), similarly \(D^{1,p,0}(U)=D^{1,p}(U)\).

As we mentioned in the introduction, we are interested in the study of 
\[
S_{p,A,B}(\Omega)=\inf\set{I_{p,A}(u;\Omega): u\in D^{1,p,A}(\Omega),~\int_{\Omega}\abs{x^Bu}^{q}\D x=1},
\]
where
\[
I_{p,A}(u;\Omega)=\int_{\Omega}\abs{x^A\nabla u}^{p}\D x,
\]
and
\[
\Omega:=(\RR+)^k\times\RR^{N-k}.
\]
Usually for \(x\in \Omega\) we will use the notation \(x=(y,z)\) for \(y\in (\RR_+)^k\) and \(z\in \RR^{N-j}\). Finally, whenever the context allows it we will write \(S_{p,A,B}\) instead of \(S_{p,A,B}(\Omega)\) and \(I_{p,A}(u)\) instead of \(I_{p,A}(u;\Omega)\).

\begin{lemma}[Scaling invariance of \(S_{p,A,B}(\Omega)\)]\label{scaling-inv}
Suppose \(R>0\) then 
\[
S_{p,A,B}(\Omega)=S_{p,A,B}(\Omega\cap B_R).
\]
\end{lemma}

\begin{proof}
On the one hand, observe that if \(U\subseteq V\) are arbitrary subsets of \(\Omega\), by extending the functions by zero outside \(U\) we can think \(C^\infty_c(U)\) as a subset of \(C^\infty_c(V)\), therefore
\[
S_{p,A,B}(V)\leq S_{p,A,B}(U),
\]
in particular this applies to \(V=\Omega\) and \(U=\Omega\cap B_R\), so \(S_{p,A,B}(\Omega)\leq S_{p,A,B}(\Omega\cap B_R)\).

To prove the reverse inequality, observe that for any \(u\in C^\infty_c(\Omega\cap B_R)\) the function
\[
u_r(x)=r^{1-\frac{N}p-a}u(r^{-1} x)
\]
belongs to \(C^\infty_c(\Omega\cap B_{rR})\) and satisfies
\[
\frac{\int_{\Omega\cap B_R}\abs{x^A\nabla u}^{p}\D x}{\pt{\int_{\Omega\cap B_R}\abs{x^Bu}^{q}\D x}^{\frac{p}{q}}}=\frac{\int_{\Omega\cap B_{rR}}\abs{x^A\nabla u_r}^{p}\D x}{\pt{\int_{\Omega\cap B_{rR}}\abs{x^Bu_r}^{q}\D x}^{\frac{p}{q}}},
\]
therefore
\[
S_{p,A,B}(\Omega\cap B_R)=S_{p,A,B}(\Omega\cap B_{rR})),\quad\forall\,r>0.
\]

Finally, for any \(\epsilon>0\) one can find \(u\in C^\infty_c(\Omega)\) such that \(\int_\Omega\abs{x^Bu}^q\D x=1\) and 
\[
I_{p,A}(u;\Omega)\leq S_{p,A,B}(\Omega)+\epsilon,
\]
but since \(u\) has compact support, we can suppose that \(\supp u\subseteq V:=\Omega\cap B_{rR}\) for some \(r>0\), and we observe that the integrals involving \(u\) are over \(V\), therefore we have
\[
S_{p,A,B}(\Omega\cap B_{R})=S_{p,A,B}(\Omega\cap B_{rR})\leq I_{p,A}(u;V)=I_{p,A}(u;\Omega)\leq S_{p,A,B}(\Omega)+\epsilon,
\]
which gives the desired reversed inequality.
\end{proof}

\begin{lemma}[Translation invariance of \(S_{p,A,B}(\Omega)\)]\label{trans-inv}
Suppose \(\xi\in\RR^{N-k}\) then
\[
S_{p,A,B}(\Omega)=S_{p,A,B}(\Omega+\xi),
\]
where we use the identification \(\xi=(0,\xi)\in\RR^k\times\RR^{N-k}\).
\end{lemma}

The proof of this lemma is obvious because \(\Omega+\xi=\Omega\) and \(I_{p,A}\) are invariant under translations in the coordinates with no factor from \(x^A\) (respectively \(x^B\)).

To prove the existence of extremals we will use the concentration-compactness principle. To do so, it is important to observe that from what we did in \cref{scaling-inv,trans-inv} we obtain that the functional
\[
I_{p,A}(u)=\int_{\Omega}\abs{x^A\nabla u}^p
\]
restricted to the manifold \(\int_{\Omega}\abs{x^B u}^{q}=1\) is invariant under the group of dilations given by the following scaling: for \(\lambda>0\) we define
\[
u_\lambda(x)=\lambda^{\frac{N}p+a-1}u(\lambda x)=\lambda^{\frac{N}{q}+b}u(\lambda x)\Rightarrow I_{p,A}(u)=I_{p,A}(u_\lambda)
\]
and additionally the functional is also translation invariant in \(\RR^{N-k}\) when \(k<N\): If \(\xi\in \RR^{N-k}\) and if \(x=(y,z)\in \Omega\)
\[
u_\xi(x)=u(y,z+\xi)\Rightarrow I_{p,A}(u)=I_{p,A}(u_\xi).
\]
We collect these two invariances and define
\begin{equation}\label{inv-tran}
u_{\lambda,\xi}(x):=\lambda^{\frac{N}p+a-1}u(\lambda y,\lambda z+\xi)
\end{equation}
whenever \(x=(y,z)\in\RR^{k}\times\RR^{N-k}\).

An important feature of the space \(D^{1,p,A}(\Omega)\) is the following:
\begin{lemma}\label{comp-lemma}
The embedding \(D^{1,p,A}(\Omega)\hookrightarrow L^{r,A}(K)\) is compact for bounded measurable sets \(K\subseteq \Omega\), whenever \(1\leq r<\frac{Np}{N-p}\).
\end{lemma}

\begin{proof}
Observe that it is enough to prove the result for \(r=1\), as if we know that the embedding \(D^{1,p,A}(\Omega)\hookrightarrow L^{1,A}(K)\) is compact, for \(1<r<\frac{Np}{N-p}\) one can use the interpolation inequality to obtain 
\[
\norm{x^Au}_{L^r(K)}\leq \norm{x^Au}_{L^{\frac{Np}{N-p}}(K)}^\theta\norm{x^Au}_{L^1(K)}^{1-\theta}\leq C\norm{x^A\nabla u}_{L^p(\Omega)}^\theta\norm{x^Au}_{L^1(K)}^{1-\theta}
\]
so if \((u_n)\subseteq D^{1,p,A}(\Omega)\) is a sequence such that \(\norm{x^A\nabla u_n}_{L^p(\Omega)}\) is bounded, then for any sub-sequence (denoted the same) such that \((x^Au_n)\) is Cauchy in \(L^{1}(K)\), then \((x^Au_n)\) is also Cauchy in \(L^{r}(K)\).
	
Let \(\mathcal{B}\) be the unit ball in \(D^{1,p,A}(\Omega)\), we will show that that \(\mathcal{B}\) is totally bounded in \(L^{1,A}(K)\). Let \(\epsilon>0\) and define
\[
K_m=\set{x\in K: \exists\;i\in\set{1,\ldots,N}\text{ such that } 0\leq x_i<\frac2m}.
\]
Observe that either \(K_m\) is empty or \(\abs{K_m}=o(1)\) as \(m\to \infty\) (since \(\abs{K}<\infty\)). Using Hölder's inequality together with \eqref{HS-type-ineq} yield
\begin{align*}
\norm{x^Au}_{L^1(K_m)}&\leq \norm{x^Au}_{L^{\frac{Np}{N-p}}(\Omega)}\abs{K_m}^{1+\frac1N-\frac1p}\\
&\leq C\norm{x^A\nabla u}_{L^p(\Omega)}\abs{K_m}^{1-\frac{N-p}{Np}}\\
&\leq C\abs{K_m}^{1-\frac{N-p}{Np}},
\end{align*}
which holds for all \(u\in \mathcal{B}\), therefore we can find \(m>0\) large such that 
\[
\norm{x^Au}_{L^1(K_m)}\leq \frac\epsilon3,\quad\forall\; u\in \mathcal{B}.
\]
	
Now consider \(\phi\in C^\infty(\mathbb{R})\) with \(0\leq\phi\leq1\), \(\abs{\phi'}\leq L\) such that
\[
\phi(t)=\begin{cases}
0 &\hbox{if } t\leq1,\\
1 &\hbox{if } t\geq2,\\
\end{cases}
\]
and define $\Phi_m(x)=\prod_{i=1}^N\phi(mx_i)$, which satisfies \(0\leq\Phi_m\leq 1\) and \(\abs{\nabla \Phi_m}\leq Lm\). Clearly the set
\[
\Phi_m\mathcal{B}=\set{\Phi_m u:u\in\mathcal B}
\]
is bounded in \(W^{1,p}(K)\). Indeed, if \(x\in \supp \Phi_m u\) then \(m^ax^A\geq 1\), therefore
\begin{align*}
\int_K \abs{\nabla\pt{\Phi_m u}}^p&\leq m^a\int_K \abs{x^A\nabla\pt{\Phi_m u}}^p\\
&\leq C_pm^a\pt{\int_K \abs{x^A\nabla u}^p+L^pm^p\int_K\abs{x^A u}^p}\\
&\leq C_pm^a\pt{\int_\Omega \abs{x^A\nabla u}^p+L^pm^p\pt{\int_K\abs{x^A u}^{\frac{Np}{N-p}}}^{1-\frac{p}N}\abs{K}^{\frac{p}N}}\\
&\leq C_{K,m}\int_\Omega \abs{x^A\nabla u}^p.
\end{align*}
Similarly \(\int_K \abs{\Phi_m u}^p\leq C_{K,m}\int_\Omega \abs{x^A\nabla u}^p\) and we can use Rellich theorem to conclude that \(\Phi_m\mathcal B\) is totally bounded in \(L^1(K)\). We claim that since \(a_i\geq0 \) for all \(i\), then  \(\Phi_m\mathcal B\) is also totally bounded in \(L^{1,A}(K)\). Indeed, observe that we have
\[
\int_{K} \abs{x^A v}\leq \pt{\max_{x\in K}x^A}\int_{K}\abs{v}\leq C_{K,A}\int_{K}\abs{v},
\]
thus if we have an \(\delta\)-cover of \(\Phi_m\mathcal{B}\) in \(L^1(K)\), then we have a \(\delta C_{K,A}\)-cover of \(\Phi_m\mathcal{B}\) in \(L^{1,A}(K)\).
	
Hence we may cover \(\phi_m\mathcal{B}\) by a finite number of balls of radius \(\frac\epsilon3>0\) in \(L^{1,A}(K)\), that is, there exist \(\set{g_1,\ldots,g_M}\subseteq L^{1,A}(K)\) such that for any \(u\in\mathcal B\) there is \(i\in\set{1,\ldots,M}\) such that
\[
\norm{x^A(\Phi_m u-g_i)}_{L^1(K)}\leq\frac\epsilon3,
\]
from here we can write
\begin{align*}
\norm{x^A(u-g_i)}_{L^1(K)}&\leq\norm{x^A(\Phi_mu-g_i)}_{L^1(K)}+\norm{x^A(u-\Phi_mu)}_{L^1(K)}\\
&\leq \frac\epsilon3+2\norm{x^Au}_{L^1(K_m)}\\
&\leq \epsilon,
\end{align*}
that is we have the desired \(\epsilon\)-cover of \(\mathcal B\) in \(L^{1,A}(K)\).
\end{proof}

\begin{remark}\label{rem-comp2}
As a consequence of the above lemma we obtain that for a bounded sequence in \(D^{1,p,A}(\Omega)\), and after passing to a sub-sequence (denoted the same), we can suppose that 
\[
x^Au_n\sublim x^Au\quad \text{ in } L^{r}_{loc}(\Omega).
\]
We will use this in two particular cases: \(r=p<\frac{Np}{N-p}\) and \(r=q<\frac{Np}{N-p}\) for \(q\) as in \eqref{crit-exp}, for \(A\neq B\) satisfying \eqref{ab-rest}.
\end{remark}

Finally, we conclude this section with a calculus result
\begin{lemma}\label{calc-lemma}
Let \(s,t\in\RR^N\) and \(p\geq 1\). There exists a constant \(C\geq0\) only depending on \(p\) such that
\[
\abs{\abs{s+t}^p-\abs{s}^p-\abs{t}^p}\leq C\pt{\abs{s}^{p-1}\abs{t}+\abs{s}\abs{t}^{p-1}}.
\]
\end{lemma}

We left proof to the reader (see for instance \cite[Calculus lemma]{BaTa2002} or \cite[Exercise 4.17]{Brezis2010}), but we remark that when \(p=2\) in fact one has \(C=1\) and we have equality in the following sense
\[
\abs{\abs{s+t}^2-\abs{s}^2-\abs{t}^2}=2\abs{s\cdot t}\leq 2\abs{s}\abs{t},
\]
thanks to the Pythagorean property of the Euclidean norm in \(\RR^N\).

\section{Existence of extremals if \(p<q\leq \frac{Np}{N-p}\)}\label{s:exis}

The main purpose of this section is to prove the existence of \(u\in D^{1,p,A}(\Omega)\) achieving the infimum in the definition of \(S_{p,A,B}\) at \eqref{best-const}. In order to prove existence of minimizers we follow \citep{Lions1985,BiaChaSzu1995,BeTrWi1996} and state the following lemma which illustrates the lack of compactness of the embedding \(D^{1,p,A}(\Omega)\hookrightarrow L^{q,B}(\Omega)\).

\begin{lemma}[Concentration-compactness]\label{cc-lemma}
Let \(A,B\in\RR^N\) satisfy \eqref{ab-rest}, such that in addition \(p<q\leq \frac{Np}{N-p}\). Let \((u_n)\subseteq D^{1,p,A}(\Omega)\) be a sequence such that there exists \(u\in D^{1,p,A}(\Omega)\) and two bounded Borel measures \(\mu,\nu\) satisfying
\begin{gather*}
u_n\rightharpoonup u \qquad\text{in }D^{1,p,A}(\Omega),\\
\abs{x^A\nabla(u_n-u)}^p\rightharpoonup \mu \qquad\text{weakly in the sense of measures},\\
\abs{x^B(u_n-u)}^{q}\rightharpoonup \nu \qquad\text{weakly in the sense of measures},\\
u_n\to u\qquad \text{a.e.}.
\end{gather*}
If we define
\begin{gather*}
\mu_\infty=\lim_{R\to\infty}\limsup_{n\to\infty }\int_{[R,\infty)^N}\abs{x^A\nabla u_n}^p,\\
\nu_\infty=\lim_{R\to\infty}\limsup_{n\to\infty }\int_{[R,\infty)^N}\abs{x^B u_n}^{q},
\end{gather*}
then
\begin{enumerate}[(i)]
	\item\label{lem-ccl1} \(S_{p,A,B}\norm{\nu}^{\frac{p}{q}}\leq \norm{\mu}\),
	\item\label{lem-ccl2} \(S_{p,A,B}\nu_\infty^{\frac{p}{q}}\leq \mu_\infty\),
	\item\label{lem-ccl3} \(\limsup\limits_{n\to\infty}\norm{x^A\nabla u_n}_p^p=\norm{x^A\nabla u}_p^p+\norm{\mu}+\mu_\infty\),
	\item\label{lem-ccl4} \(\limsup\limits_{n\to\infty}\norm{x^Bu_n}_{q}^{q}=\norm{x^B u}_{q}^{q}+\norm{\nu}+\nu_\infty\), and
	\item\label{lem-ccl5} if \(u=0\) and \(S_{p,A,B}\norm{\nu}^{\frac{p}{q}}= \norm{\mu}\)
	then both \(\mu\) and \(\nu\) are concentrated at (no more than) one point \(x_0\in \overline{\Omega}\). 
\end{enumerate}
\end{lemma}

Before proving this lemma, we state a result from measure theory that is probably well known by now, but for the sake of completeness we will include a proof in the \cref{mlemms}

\begin{restatable}{lemma}{measulema}\label{measu-lem}
	Let \(\Omega\subseteq\RR^N\) be an open set, and let \(\nu\) and \(\mu\) be non-negative bounded Borel measures on \(\overline{\Omega}\) satisfying
\begin{equation}\label{condnumu}
\pt{\int_{\Omega}\abs{\varphi}^q\D \nu}^{\frac1q}\leq C_0\pt{\int_{\Omega}\abs{\varphi}^p\D\mu}^\frac1p\qquad\forall\,\varphi\in C^\infty_c(\RR^N)
\end{equation}
for some \(1<p<q<\infty\) and \(C_0>0\). Then there exists \(J\subseteq \NN\), \(\set{x_j}_{j\in J}\subseteq\overline{\Omega}\), and \(\set{\nu_j}_{j\in J}\subseteq(0,\infty)\) such that
\begin{gather*}
\nu=\sum_{j\in J}\nu_j\delta_{x_j},\\
\mu\geq C_0^{-p}\sum_{j\in J}\nu_j^{\frac{p}q}\delta_{x_j},
\end{gather*}
where \(\delta_{x}\) denotes the Dirac measure in \(\RR^N\) centered at \(x\).

If in addition one has \(\nu(\overline\Omega)^{\frac1q}\geq C_0\mu(\overline{\Omega})^{\frac1p}\), then \(J\) has at most one element. If \(J=\set{j_0}\), then
\[
\nu=\nu_0\delta_{x_{0}}=C_0^p\nu_0^{-\frac{p}q}\mu
\]
for some \(\nu_0>0\).
\end{restatable}

\begin{proof}[Proof of \cref{cc-lemma}]
If we denote \(v_n=u_n-u\), then for each \(\varphi\in C^\infty_c(\RR^N)\) we can apply the Hardy-Sobolev inequality \eqref{HS-type-ineq} to \(v_n\varphi\in D^{1,p,A}(\Omega)\) to obtain
\begin{equation}\label{esti00}
S_{p,A,B}^{\frac{q}{p}}\int_{\Omega}\abs{x^B v_n\varphi}^{q}\leq \pt{\int_{\Omega}\abs{x^A \nabla(v_n\varphi)}^p}^{\frac{q}{p}}.
\end{equation}
and using \cref{calc-lemma}, we have
\begin{align}\label{esti11}
\begin{split}
\int_{\Omega}\abs{x^A \nabla(v_n\varphi)}^p&=\int_{\Omega}\abs{x^A v_n\nabla\varphi+x^A\varphi \nabla v_n}^p\\
&\leq \int_{\Omega}\abs{x^A\varphi \nabla v_n}^p+\int_{\Omega}\abs{x^A v_n\nabla\varphi}^p\\
&\qquad +C\left(\int_{\Omega}\abs{x^A v_n\nabla\varphi}^{p-1}\abs{x^A\varphi \nabla v_n}\right.\\
&\qquad\left.+\int_{\Omega}\abs{x^A v_n\nabla\varphi}\abs{x^A\varphi \nabla v_n}^{p-1}\right)\\
&\leq \int_{\Omega}\abs{x^A\varphi \nabla v_n}^p+\int_{\Omega}\abs{x^A v_n\nabla\varphi}^p\\
&\qquad +C\pt{\int_{\Omega}\abs{x^A v_n\nabla\varphi}^{p}}^{1-\frac1p}\pt{\int_{\Omega}\abs{x^A\varphi \nabla v_n}^p}^{\frac1p}\\
&\qquad +C\pt{\int_{\Omega}\abs{x^A v_n\nabla\varphi}^p}^{\frac1p}\pt{\int_{\Omega}\abs{x^A\varphi \nabla v_n}^{p}}^{1-\frac1p}\\
&=\int_{\Omega}\abs{\varphi}^p\D\mu+o_n(1),
\end{split}
\end{align}
where \(o_n(1)\) is a quantity that goes to zero as \(n\) goes to infinity. In the above estimate we have used \(\abs{x^A\nabla v_n}^p\rightharpoonup \mu\) and \(x^Av_n\sublim 0\) in \(L^p_{loc}(\Omega)\) since \(\Omega\cap \supp\varphi\) is compact (see \cref{rem-comp2}).

After sending \(n\to\infty\) in the above estimate we obtain
\begin{equation}\label{varphiineq}
S_{p,A,B}^{\frac{q}{p}}\int_{\Omega}\abs{\varphi}^{q}\D\nu\leq \pt{\int_{\Omega}\abs{\varphi}^p\D \mu}^{\frac{q}{p}},\qquad\forall\,\varphi\in C^\infty_c(\RR^N).
\end{equation}
thus we are in the scenario of \cref{measu-lem}, so we keep that in mind as we continue. In particular we know that if \(u\equiv 0\) then there exists \(J\subseteq\NN\) and points in \(x_j\in\overline{\Omega}\) such that
\begin{gather*}
\nu=\sum_{j\in J}\nu_j\delta_{x_j},\\
\mu\geq S_{p,A,B}\sum_{j\in J}\nu_j^{\frac{p}{q}}\delta_{x_j}.
\end{gather*}

Firstly we see that (\cref{lem-ccl1}) follows directly from \eqref{varphiineq} by an approximation scheme. To prove (\cref{lem-ccl2}) we consider a smooth function \(\psi_R:\RR\to[0,1]\) such that
\[
\psi_R(x)=\begin{dcases}
0&\text{if }x\leq R,\\
1&\text{if }x\geq R+1,\\
\end{dcases}
\]
and let \(\varphi_R(x)=\prod_{i=1}^N\psi_R(x_i)\) so that \(\varphi_R\equiv 1\) on \([R+1,\infty)^N\) and \(\varphi_R\equiv 0\) on the complement of \((R,\infty)^N\). We claim that
\begin{gather*}
\mu_\infty=\lim_{R\to\infty}\limsup_{n\to\infty }\int_{\Omega}\abs{x^A\varphi_R\nabla v_n}^p,\\
\nu_\infty=\lim_{R\to\infty}\limsup_{n\to\infty }\int_{\Omega}\abs{x^B\varphi_Rv_n}^{q}.
\end{gather*}
Indeed, notice that by hypothesis \(v_n\rightharpoonup 0\) in \(D^{1,p,A}(\Omega)\) hence
\[
\abs{x^A\nabla u_n}^p\rightharpoonup \abs{x^A \nabla u}^p+ \mu\qquad\text{ weakly as measures},
\]
and thanks to the Brezis-Lieb lemma \cite{BreLieb1983} we have
\[
\abs{x^B u_n}^{q}\rightharpoonup \abs{x^B u}^{q}+\nu\qquad\text{ weakly as measures},
\]
therefore
\begin{gather*}
\limsup_{n\to\infty }\int_{[R,\infty)^N}\abs{x^A\nabla v_n}^p=\limsup_{n\to\infty }\int_{[R,\infty)^N}\abs{x^A\nabla u_n}^p-\int_{[R,\infty)^N}\abs{x^A\nabla u}^p,\\
\limsup_{n\to\infty }\int_{[R,\infty)^N}\abs{x^B v_n}^{q}=\limsup_{n\to\infty }\int_{[R,\infty)^N}\abs{x^B v_n}^{q}-\int_{[R,\infty)^N}\abs{x^B v}^{q},
\end{gather*}
and consequently
\begin{gather*}
\lim_{R\to\infty}\limsup_{n\to\infty }\int_{[R,\infty)^N}\abs{x^A\nabla v_n}^p=\lim_{R\to\infty}\pt{\limsup_{n\to\infty }\int_{[R,\infty)^N}\abs{x^A\nabla u_n}^p-\int_{[R,\infty)^N}\abs{x^A\nabla u}^p}=\mu_\infty,\\
\lim_{R\to\infty}\limsup_{n\to\infty }\int_{[R,\infty)^N}\abs{x^B v_n}^{q}=\lim_{R\to\infty}\pt{\limsup_{n\to\infty }\int_{[R,\infty)^N}\abs{x^B v_n}^{q}-\int_{[R,\infty)^N}\abs{x^B v}^{q}}=\nu_\infty.
\end{gather*}
On the one hand we notice that for any \(R>0\) we have
\[
\int_{[R+1,\infty)^N}f\leq  \int_{\Omega}f\varphi_R \leq \int_{[R,\infty)^N}f
\]
for any \(f\in L^1(\Omega)\), thus we conclude that
\begin{gather*}
\mu_\infty=\lim_{R\to\infty}\limsup_{n\to\infty }\int_{\Omega}\abs{x^A\nabla v_n\varphi_R}^p,\\
\nu_\infty=\lim_{R\to\infty}\limsup_{n\to\infty }\int_{\Omega}\abs{x^B v_n\varphi_R}^{q},
\end{gather*}
and our claim is proved. On the other hand, if we use \(\varphi_R\) in \eqref{esti00}, and with the help of \cref{calc-lemma} we obtain
\begin{align}\label{esti22}
\begin{split}
S_{p,A,B}\pt{\int_{\Omega}\abs{x^B v_n\varphi_R}^{q}}^{\frac{p}{q}}&\leq \int_{\Omega}\abs{x^A \varphi_R\nabla v_n+x^Av_n\nabla \varphi_R}^p\\
&\leq \int_{\Omega}\abs{x^A \varphi_R\nabla v_n}^p+o_n(1),
\end{split}
\end{align}
hence (\cref{lem-ccl2}) follows by taking the limits in \eqref{esti22}. 

To check (\cref{lem-ccl3}) we observe that
\begin{align*}
\limsup_{n\to\infty}\int_\Omega \abs{x^A\nabla u_n}^p&=\limsup_{n\to\infty}\pt{\int_\Omega \varphi_R\abs{x^A\nabla u_n}+\int_\Omega (1-\varphi_R)\abs{x^A\nabla u_n}^p}\\
&=\limsup_{n\to\infty}\int_\Omega \varphi_R\abs{x^A\nabla u_n}+\int_\Omega (1-\varphi_R)\D\mu+\int_\Omega (1-\varphi_R)\abs{x^A\nabla u}^p,
\end{align*}
thus if \(R\to\infty\) we obtain that
\[
\limsup_{n\to\infty}\int_\Omega \abs{x^A\nabla u_n}^p=\mu_\infty+\norm{\mu}+\norm{x^A\nabla u}_p^p,
\]
by Lebesgue's dominated convergence theorem. Similarly we obtain (\cref{lem-ccl4}), that is 
\[
\limsup_{n\to\infty}\int_\Omega \abs{x^B u_n}^{q}=\nu_\infty+\norm{\nu}+\norm{x^B u}_{q}^{q}.
\]

Finally the fact in (\cref{lem-ccl5}) saying that both \(\nu\) and \(\mu\) concentrate at a single point \(x_0\in\overline{\Omega}\) is a direct corollary of \cref{measu-lem}.
\end{proof}

To prove the existence of extremals, consider \((u_n)\subseteq D^{1,p,A}(\Omega)\) a minimizing sequence, that is
\begin{equation}\label{minimizing-seq}
I_{p,A}(u_n)=\int_{\Omega}\abs{x^A\nabla u_n}^p\sublim_{n\to\infty} S_{p,A,B},\quad
\int_{\Omega}\abs{x^B u_n}^{q} = 1,
\end{equation}
and we will show that we can extract from \(u_n\) a limit. To do so, we recall that thanks to the invariance collected in \eqref{inv-tran}, we see that if \((u_n)_{n\in\NN}\) is a minimizing sequence, then
\begin{equation}\label{rem-invariance}
	\tilde u_n(x)=\lambda_n^{\frac{N}p+a-1}u_n(\lambda_n y,\lambda_nz+\xi_n)
\end{equation}
is also a minimizing sequence, for any choice of \(\lambda_n>0\) and \(\xi_n\in \RR^{N-k}\). If \(k=N\) we will understand that 
\[
\tilde u_n(x)=\lambda_n^{\frac{N}p+a-1}u_n(\lambda_nx)=\lambda_n^{\frac{N}p+a-1}u_n(\lambda_n y,\lambda_n z).
\]

Before the proof of \cref{thm1} we need the following definition: For \(\lambda>0\) and \(\xi\in \RR^{N-k}\), the set \(\Omega_\lambda(\xi)\) is defined as
\begin{equation}
\Omega_\lambda(\xi)=\set{(y,z)\in \Omega: \exists\,i\text{ such that }0<y_i<\lambda,\ \abs{z-\xi}<\lambda},
\end{equation}
and the following result holds:
\begin{restatable}{lemma}{measulemb}\label{rem_lim}
For each \(f\in L^1(\Omega)\) satisfying \(\int_\Omega\abs{f}=L>0\), the function
\[
Q(\lambda)=\sup_{\xi\in \RR^{N-k}}\int_{\Omega_{\lambda}(\xi)} \abs{f}
\]
satisfies
\begin{enumerate}[(i)]
	\item\label{lem-cc1} \(Q(\lambda)\sublim\limits_{\lambda\to0}0\).
	\item\label{lem-cc2} \(Q(\lambda)\sublim\limits_{\lambda\to\infty}L\).
	\item\label{lem-cc3} \(Q:[0,\infty)\to\RR\) is continuous.
	\item\label{lem-cc4} If \(Q(\lambda)>0\) then the supremum is achieved by some \(\xi\in\RR^{N-k}\).
\end{enumerate}
\end{restatable}

This lemma is standard in the context of concentration functions, but we provide a proof in \cref{mlemms} for the convenience of the reader. 

We are now in shape to prove \cref{thm1}:

\begin{proof}[\textbf{Proof of \cref{thm1}}]
We consider 
\[
Q_n(\lambda)=\sup_{\xi\in \RR^{N-k}}\int_{\Omega_{\lambda}(\xi)} \abs{x^Bu_n}^{q},
\]
the Levy concentration function for the sequence of measures \(\rho_n=\abs{x^Bu_n}^{q}\). We observe that by \cref{rem_lim} (\cref{lem-cc1,lem-cc2,lem-cc3}), for each fixed \(n\) we can find \(\lambda_n\in \RR_+\) such that
\[
Q_n(\lambda_n)=\frac12,
\]
and by \cref{rem_lim} (\cref{lem-cc4}), we can find \(\xi_n\subseteq\RR^{N+k}\) such that
\[
Q_n(\lambda_n)=\int_{\Omega_{\lambda_n}(\xi_n)} \abs{x^Bu_n}^{q}=\frac12.
\]
Hence, thanks to \eqref{rem-invariance} if we replace \(u_n\) by \(\lambda_n^{\frac{N}p+a-1}u_n(\lambda_n y,\lambda_nz+\xi_n)\) we can suppose from now on that the sequence \(u_n\) satisfies
\begin{equation}\label{assump1}
\sup_{\xi\in \RR^{N-k}}\int_{\Omega_{1}(\xi)} \abs{x^Bu_n}^{q}=\int_{\Omega_{1}(0)} \abs{x^Bu_n}^{q}=\frac12
\end{equation}

Now, the sequence \(u_n\) is bounded in \(D^{1,p,A}(\Omega)\), thus, after extracting a sub-sequence (denoted the same), we can suppose the existence of \(u\in D^{1,p,A}(\Omega)\) such that
\begin{gather*}
u_n\rightharpoonup u \qquad\text{weakly in }D^{1,p,A}(\Omega)\\
\abs{x^A\nabla(u_n-u)}^p\rightharpoonup \mu \qquad\text{weakly in the sense of measures}\\
\abs{x^B(u_n-u)}^{q}\rightharpoonup \nu \qquad\text{weakly in the sense of measures}\\
u_n\to u\qquad \text{a.e.}.
\end{gather*}
With the help of \cref{cc-lemma} we obtain
\begin{gather*}
S_{p,A,B}=\lim_{n\to\infty}\norm{x^A\nabla u_n}_p^p=\norm{x^A\nabla u}_p^p+\mu(\overline{\Omega})+\mu_\infty\\
1=\lim_{n\to\infty}\norm{x^B u_n}_{q}^{q}=\norm{x^Bu}_{q}^{q}+\nu(\overline{\Omega})+\nu_\infty
\end{gather*}
where
\begin{gather*}
\mu_\infty=\lim_{R\to\infty}\limsup_{n\to\infty }\int_{[R,\infty)^N}\abs{x^A\nabla u_n}^p,\\
\nu_\infty=\lim_{R\to\infty}\limsup_{n\to\infty }\int_{[R,\infty)^N}\abs{x^B u_n}^{q}.
\end{gather*}
Additionally, from \cref{cc-lemma} we know that \(S_{p,A,B}\nu(\overline{\Omega})^{\frac{p}{q}}\leq \mu(\overline{\Omega})\) and \(S_{p,A,B}\nu_\infty^{\frac{p}{q}}\leq \mu_\infty\), therefore we can write, with the aid of \eqref{HS-type-ineq},
\begin{align*}
S_{p,A,B}&=\lim_{n\to\infty}\norm{x^A\nabla u_n}_p^p=\norm{x^A\nabla u}_p^p+\norm{\mu}+\mu_\infty\\
&\geq S_{p,A,B}\spt{\pt{\norm{x^Bu}_{q}^{q}}^{\frac{p}{q}}+\norm{\nu}^{\frac{p}{q}}+\nu_\infty^{\frac{p}{q}}}\\
\end{align*}
thus
\[
\pt{\norm{x^Bu}_{q}^{q}}^{\frac{p}{q}}+\norm{\nu}^{\frac{p}{q}}+\nu_\infty^{\frac{p}{q}}\leq 1=\norm{x^Bu}_{q}^{q}+\norm{\nu}+\nu_\infty.
\]
But \(p<q\), and the three quantities are in \([0,1]\), so the only possibility is that exactly one of them is \(1\) and the other two are \(0\).

Observe that by \eqref{assump1} we have that \(\nu_{\infty}\leq \frac12\), therefore it must be \(0\). So there remain two cases: either \(\norm{x^Bu}_q=1\) and \(\norm{\nu}=0\), which gives the desired minimizer as we deduce that \(\norm{x^A\nabla u}_p=S_{p,A,B}\); or \(u\equiv 0\) and \(\norm{\nu}=1\). Therefore, in order to conclude we have to show that the latter case cannot happen.

If \(\norm{\nu}=1\), \(u\equiv 0\) and \(\norm{\mu}\leq S_{p,A,B}=S_{p,A,B}\norm{\nu}^{\frac{p}{q}}\), then \((v)\) of \cref{cc-lemma} applies and both \(\mu\) and \(\nu\) are concentrated at a single point \(x_0\in\overline{\Omega}\).
%\newline

\begin{claim}
\(x_0\) has the form \((y_0,z_0)\in \partial((\RR_+)^k)\times \RR^{N-k}\), that is at least one of the coordinates of \(y_0\) must vanish. If \(k=N\) we understand that \(x_0\in\partial((\RR_+)^N)\).
\end{claim}

Before proving the claim, let us conclude that this claim implies the impossibility of \(\norm{\nu}=1\) and \(u=0\). If \(x_0=(y_0,z_0)\in\mathcal \partial((\RR_+)^k)\times \RR^{N-k}\), then \(x_0\in \Omega_1(\xi_0)\) and by our construction of the minimizing sequence together with the choice of \((\lambda_n,\xi_n)\) we have
\[
\frac12=\sup_{\xi\in\RR^{N-k}}\int_{\Omega_1(\xi)} \abs{x^B u_n}^{q}\geq \int_{\Omega_1(\xi_0)}\abs{x^B u_n}^{q}\sublim \nu(\Omega_1(\xi_0))=\norm{\nu}=1,
\]
a clear contradiction.

To prove the claim we consider two cases: \(q<\frac{Np}{N-p}\), and \(q=\frac{Np}{N-p}\) with \(S_{p,A,A}<S_p\). Firstly, if \(q<\frac{Np}{N-p}\) we can argue as follows: since \(x^{A}u_n\sublim x^{A}u=0\) in \(L^{q}(K)\) for any bounded \(K\subseteq\Omega\) (by \cref{rem-comp2}), we can consider \(0<r<R<\infty\) to obtain
\begin{align*}
\int_{[r,R]^k\times B_R^{N-k}(0)}\abs{x^{B}u_n}^{q}\D z\D y&=\int_{[r,R]^k\times B_R^{N-k}(0)}\abs{x^{A}u_n}^{q}x^{(B-A)q}\D z\D y\\
&\leq \pt{\sup_{[r,R]^k\times B_R^{N-k}(0)} x^{(B-A)q}}\int_{[r,R]^k\times B_R^{N-k}(0)}\abs{x^{A}u_n}^{q}\D z\D y\\
&\leq \pt{\prod_{i=1}^kr^{(b_i-a_i)q}}\int_{[r,R]^k\times B_R^{N-k}(0)}\abs{x^{A}u_n}^{q}\D z\D y\\
&\leq r^{(b-a)q}\int_{[r,R]^k\times B_R^{N-k}(0)}\abs{x^{A}u_n}^{q}\D z\D y\\
&\sublim_{n\to\infty}0,
\end{align*}
because \(b_i-a_i\leq 0\) for all \(i\). This implies that if \(B\subseteq\RR^N\) is any ball such that \(\dist(\mathcal A,B)>0\) where \(\mathcal A=\partial((\RR_+)^k)\times \RR^{N-k}\), then
\[
\nu(B)=0,
\]
thus the only possibility is that \(x_0\in \mathcal A\).

Secondly, if \(q=\frac{Np}{N-p}\) with \(S_{p,A,A}<S_p\), and if \(u_n\rightharpoonup 0\) in \(D^{1,p,A}(\Omega)\) is a minimizing sequence, then Ekeland's variational principle tells us that for any \(\varphi\in D^{1,p,A}(\Omega)\) we have
\begin{equation}\label{eq-ekel}
\int_{\Omega}x^{Ap}\abs{\nabla u_n}^{p-2}\nabla u_n\cdot \nabla\varphi=S_{p,A,A}\int_{\Omega}x^{Aq}\abs{u_n}^{q-2}u_n\varphi+o(1),
\end{equation}
where \(o(1)\) is a quantity that goes to zero as \(n\) goes to infinity.

If we consider \(\psi\in C^\infty_c(\Omega)\) arbitrary, then \(\varphi=\psi^pu_n\in D^{1,p,A}(\Omega)\) is a valid test function in \eqref{eq-ekel}. On the one hand we have
\begin{align}
\int_{\Omega}x^{Ap}\abs{\nabla u_n}^{p-2}\nabla u_n\cdot \nabla\varphi&=\int_{\Omega}\abs{x^A\psi\nabla u_n}^p+p\int_{\Omega}x^{Ap}u_n\psi^{p-1}\abs{\nabla u_n}^{p-2}\nabla u_n\cdot \nabla\psi\nonumber\\
&=\int_{\Omega}\abs{x^A\psi\nabla u_n}^p+o(1)\label{onh1},
\end{align}
since
\[
\abs{\int_{\Omega}x^{Ap}u_n\psi^{p-1}\abs{\nabla u_n}^{p-2}\nabla u_n\cdot \nabla\psi}\leq \pt{\int_{\Omega}\abs{x^{A}\psi\nabla u_n}^{p}}^{1-\frac1p}\pt{\int_{\Omega}\abs{x^{A}u_n \nabla\psi}^p}^{\frac1p}=o(1),
\]
because \(u_n\rightharpoonup 0\) in \(D^{1,p,A}(\Omega)\) implies, after passing to a sub-sequence denoted the same, that \(x^Au_n\to 0\) in \(L^p_{loc}(\Omega)\), by the compactness of the embedding \(D^{1,p,A}(\Omega)\hookrightarrow L^{p,A}(K)\) when \(K\) is bounded, in particular since \(\psi\) has compact support inside \(\Omega\), so does its gradient, therefore
\[
\int_{\Omega}\abs{x^Au_n\nabla \psi}=o(1).
\]
Additionally we know that \(x_i\) is bounded below over \(\supp\psi\) for all \(i\), in particular we can find a constant \(C>0\) such that
\[
\abs{\nabla (x^A)}=\abs{x^A\sum_{i=1}^k\frac{a_i}{x_i}e_i}\leq Cx^A\qquad\forall\,x\in \supp \psi,
\]
obtaining as a consequence
\[
\int_{\Omega}\abs{\nabla(x^A)u_n\psi}\leq C\int_{\Omega}\abs{x^Au_n\psi}=o(1).
\]
Therefore, \cref{calc-lemma} gives
\[
\int_{\Omega}\abs{\nabla\pt{x^A\psi u_n}}^p\leq \int_{\Omega}\abs{x^A\psi\nabla u_n}^p+o(1),
\]
which together with \eqref{onh1} implies
\begin{equation}\label{onh3}
\int_{\Omega}\abs{\nabla\pt{x^A\psi u_n}}^p\leq \int_{\Omega}x^{Ap}\abs{\nabla u_n}^{p-2}\nabla u_n\cdot \nabla\psi+o(1).
\end{equation}

On the other hand
\begin{align}
\int_{\Omega}x^{Aq}\abs{u_n}^{q-2}u_n\varphi&=\int_{\Omega}x^{Aq}\abs{u_n}^{q}\psi^p\nonumber\\
&\leq \pt{\int_{\Omega}\abs{x^{A}u_n}^{q}}^{1-\frac{p}{q}}\pt{\int_{\Omega}\abs{x^{A}\psi u_n}^{q}}^{\frac{p}q}\nonumber\\
&=\pt{\int_{\Omega}\abs{x^{A}\psi u_n}^{q}}^{\frac{p}{q}}\label{onh4},
\end{align}
since \(\int_{\Omega}\abs{x^{A}u_n}^{q}=1\).

In conclusion, by using \eqref{eq-ekel}, \eqref{onh3}, \eqref{onh4} and Sobolev's inequality we obtain
\[
S_p\pt{\int_{\Omega}\abs{x^A\psi u_n}^{q}}^{\frac{p}{q}}\leq S_{p,A,A}\pt{\int_{\Omega}\abs{x^A\psi u_n}^{q}}^{\frac{p}{q}}+o(1),
\]
and since we are supposing \(S_{p,A,A}<S_{p}\), the above estimate yields
\[
\int_{\Omega}\abs{x^A\psi u_n}^{q}=o(1)
\]
for \(\psi\in C^\infty_c(\Omega)\). If \(B\subseteq \RR^N\) is any ball such that \(\dist(\mathcal A,B)>0\), where \(\mathcal A\) is as before, then \(\nu(B)=0\), as we can take \(\psi\equiv 1\) on \(B\), \(\psi\in C^\infty_c(\Omega)\), and just as in the case \(q<\frac{Np}{N-p}\) we deduce that \(\nu\) must be supported on \(\mathcal A\).
\end{proof}

\section{The case \(q=\frac{Np}{N-p}\) and the proof of \cref{thm2}}\label{s:sob}

Here we recall why this case was expected to be different from the case \(p<q<\frac{Np}{N-p}\), together with some conditions which guarantee \(S_{p,A,A}<S_p\) (and as a consequence the existence of minimizers).

We first observe that the condition \(q=\frac{Np}{N-p}\) is equivalent to saying \(A=B\), and the additional condition required for the existence of minimizers takes the form \(S_{p,A,A}<S_p\), the classical Sobolev best constant. Firstly we will check that \(S_{p,A,A}\leq S_p\) for any \(1<p<N\) and \(A\in \RR^N\).

\begin{proposition}\label{prop-Sp}
If \(1<p<N\) then
\[
S_{p,A,A}\leq S_p.
\]
\end{proposition}
\begin{proof}
Let \(\xi\in\Omega\) be fixed and \(\lambda>0\). Now, for arbitrary \(u\in C^\infty_c(\RR^N)\) we consider \(v_\lambda\in C^\infty_c(\RR^N)\) defined by
\[
v_\lambda(x)=\lambda^{\frac{N}p-1}u(\lambda(x-\xi)).
\]
Since the support of \(u\) is compact in \(\RR^N\) and \(\xi\in\Omega\), we know that for sufficiently large \(\lambda\)  the support of \(v_\lambda\) is contained in \(\Omega\), and we can think that \(v_\lambda\in C^\infty_c(\Omega)\), hence
\begin{align*}
\int_{\Omega}\abs{x^A\nabla v_\lambda(x)}^p\D x&=\int_{\lambda(\Omega-\xi)}\abs{\pt{\xi+\frac{z}{\lambda}}^A\nabla u(z)}^p\D z\\
&\sublim_{\lambda\to \infty}\xi^{pA}\int_{\RR^N}\abs{\nabla u}^p,
\end{align*}
thanks to Lebesgue's dominated convergence. Similarly
\[
\int_{\Omega}\abs{x^Av_{\lambda}(x)}^{\frac{Np}{N-p}}\sublim_{\lambda\to \infty}\xi^{\frac{Np}{N-p}A}\int_{\RR^N}\abs{u}^{\frac{Np}{N-p}},
\]
hence we conclude that 
\[
S_{p,A,A}(\Omega)\leq \frac{\int_{\Omega}\abs{x^A\nabla v_\lambda}^p}{\pt{\int_{\Omega}\abs{x^Av_\lambda}^{\frac{Np}{N-p}}}^{\frac{N-p}{N}}}\sublim_{\lambda\to\infty}\frac{\int_{\RR^N}\abs{\nabla u}^p}{\pt{\int_{\RR^N}\abs{u}^{\frac{Np}{N-p}}}^{\frac{N-p}{N}}},
\]
and because the above holds for every \(u\in C^\infty_c(\RR^N)\) we conclude that
\[
S_{p,A,A}\leq S_p.
\]
\end{proof}

Thus we have two possibilities, either  \(S_{p,A,A}(\Omega)<S_p\) or \(S_{p,A,A}(\Omega)=S_p\), and as we mentioned in the introduction, both cases may occur depending on how we choose \(A\) as we can see for the case \(p=2\):

\begin{proposition}[\cref{thm2} (\cref{thm2i})]\label{prop3}
Suppose that \(\sum_{i=1}^k a_i(1-a_i)>0\). If \(N\geq 4\), then \(S_{2,A,A}<S_2\).
\end{proposition}

\begin{proof}
For \(R>1\) to be chosen, take a ball \(B\subset (1,R)^N\) and take an arbitrary \(v\) in \(C^\infty_c(B)\) satisfying \(\int_{B}\abs{v}^{\frac{2N}{N-2}}=1\), then \(u=x^{-A}v\in C^\infty_c(B)\) and a direct computation shows that \(\int_{B}\abs{x^Au}^{\frac{2N}{N-2}}=1\) and that
\begin{align}
S_{2,A,A}(\Omega)&\leq \int_B\abs{x^A\nabla u}^2\notag\\
&= \int_B\abs{\nabla v-\sum_{i=1}^k\frac{a_i}{x_i}ve_i}^2\notag\\
&= \int_B\spt{\abs{\nabla v}^2+\sum_{i=1}^ka_i ^2\abs{\frac{v}{x_i}}^2-2\sum_{i=1}^ka_i \frac{v\partial_{x_i}v}{x_i}}\notag\\
&=\int_{B}\abs{\nabla v}^2-\sum_{i=1}^ka_i(1-a_i)\int_{B}\abs{\frac{v}{x_i}}^2\label{ineq-fl}.
\end{align}
	
Since \(1\leq x_i\leq R\) for every \(x\in B\) we have
\[
\frac{1}{R^2}\int_{B}\abs{v}^2\leq \int_{B}\abs{\frac{v}{x_i}}^2\leq \int_{B}\abs{v}^2,
\]
therefore, if \(0<a_i<1\) one has
\[
a_i(1-a_i)\int_{B}\abs{\frac{v}{x_i}}^2\geq \frac{a_i(1-a_i)}{R^2}\int_{B}\abs{v}^2,
\]
whereas if \(a_i\geq 1\) it holds
\[
a_i(1-a_i)\int_{B}\abs{\frac{v}{x_i}}^2\geq a_i(1-a_i)\int_{B}\abs{v}^2.
\]
	
Define \(\lambda:=R^{-2}\sum_{0<a_i<1}a_i(1-a_i)-\sum_{a_i\geq 1}a_i(a_i-1)\), then from \eqref{ineq-fl} and the above estimates we can write
\[
S_{2,A,A}(\Omega)\leq \int_{B}\abs{\nabla v}^2-\lambda\int_{B}\abs{v}^2,
\]
and as a consequence we obtain
\[
S_{2,A,A}(\Omega)\leq \inf\set{\int_{B}\abs{\nabla v}^2-\lambda\int_{B}\abs{v}^2: \int_{B}\abs{v}^{\frac{2N}{N-2}}=1}.
\]
However, from \cite[Lemma 1.1]{BreNir1983} we know that if \(\lambda>0\) and \(N\geq 4\) then
\[
\inf\set{\int_{B}\abs{\nabla v}^2-\lambda\int_{B}\abs{v}^2: \int_{B}\abs{v}^{\frac{2N}{N-2}}=1}<\inf\set{\int_{B}\abs{\nabla v}^2: \int_{B}\abs{v}^{\frac{2N}{N-2}}=1}=S_2.
\]
To conclude we consider the function
\[
\Lambda(R):=R^{-2}\sum_{0<a_i<1}a_i(1-a_i)-\sum_{a_i\geq 1}a_i(a_i-1),
\]
which is continuous and it verifies \(\Lambda(1)>0\) by our hypothesis over the \(a_i\)'s, hence we can select \(R_0>1\) such that \(\lambda:=\Lambda(R_0)>0\).
\end{proof}

\begin{proposition}[\cref{thm2} (\cref{thm2ii})]\label{prop-noext}
Let \(A\in\RR^N\) satisfy \(a_i\geq 1\) for all \(i\in\set{1,\ldots,k}\), then
\[
S_{2,A,A}=S_2.
\]
and \(S_{2,A,A}\) is not achieved in \(D^{1,2,A}(\Omega)\).
\end{proposition}

\begin{proof}
We need to establish that \(S_2\leq S_{2,A,A}\), to do so take \(\epsilon>0\) and \(u\in C^\infty_c(\Omega)\) such that  \(\int_{\Omega}\abs{x^Au}^{\frac{2N}{N-2}}=1\) and  \(\int_{\Omega}\abs{x^A\nabla u}^2\leq S_{2,A,A}+\epsilon\). Consider \(v=x^Au\) which belongs to \(C^\infty_c(\Omega)\) and, since \(a_i\geq 1\) for all \(i\), it verifies
\begin{align*}
S_2&=S_2(\Omega)\\
&\leq \int_\Omega\abs{\nabla v}^2\\
&\leq\int_\Omega\abs{\nabla v}^2+\sum_{i=1}^ka_i(a_i-1)\int_\Omega\abs{\frac{v}{x_i}}^2\\
&= \int_\Omega\abs{x^A\nabla u}^2\\
&\leq S_{2,A,A}+\epsilon,
\end{align*}
therefore \(S_2
\leq S_{2,A,A}\).

Additionally, if \(S_{2,A,A}\) is attained by some \(u\in D^{1,2,A}(\Omega)\) then we could repeat the above calculation for \(v=x^Au\) to obtain
\begin{align*}
S_2&\leq \int_\Omega\abs{\nabla v}^2\\
&\leq\int_\Omega\abs{\nabla v}^2+\sum_{i=1}^ka_i(a_i-1)\int_\Omega\abs{\frac{v}{x_i}}^2\\
&=\int_\Omega\abs{x^A\nabla u}^2\\
&=S_{2,A,A},
\end{align*}
with equality throughout since \(S_2(\Omega)=S_{2,A,A}\). Also, since \(x^{A-e_i}u\in L^2(\Omega)\) we obtain that \(v\in D^{1,2}(\Omega)\), thus the above equality tells us that \(v\) is in fact an extremal for \(S_2(\Omega)\), which would imply that \(v\) is an extremal for \(S_2(\RR^N)\). Therefore, after possibly a translation, \(v\) must be a member of the Aubin-Talenti family, that is \(v(x)=(\alpha+\beta\abs{x}^2)^{-\frac{N-2}{2}}\). But since \(v\) is radially symmetric we have
\[
S_2(\RR^N)=\frac{\int_{\RR^N} \abs{\nabla v}^2}{\pt{\int_{\RR^N} \abs{v}^{\frac{2N}{N-2}}}^{\frac{N-2}N}}=\frac{2^k\int_{\Omega} \abs{\nabla v}^2}{\pt{2^k\int_{\Omega} \abs{v}^{\frac{2N}{N-2}}}^{\frac{N-2}N}}=2^{\frac{2k}N}S_2(\Omega)>S_2(\Omega),
\]
since \(k\geq 1\), which is a contradiction.
\end{proof}

\section{The case \(q=p\).}\label{s:har}

In this case we are in a scenario that resembles Hardy's inequality \cite[Theorem 330]{HaLi1952}
\begin{equation}\label{hardy-ineq}
\int_0^\infty \abs{s^{\alpha-1}v}^p\leq \abs{\frac{p}{p(1-\alpha)-1}}^p\int_0^\infty \abs{s^{\alpha}v'}^p
\end{equation}
which is valid for any function \(v\in C^\infty(\RR)\) satisfying either \(v(0)=0\), \(p>1\) and \(\alpha<1-\frac1p\), or \(\lim_{s\to\infty}v(s)=0\), \(p>1\) and \(\alpha>1-\frac1p\). It is important to mention that the constant \(\abs{\frac{p}{1-p(1-\alpha)}}^p\) is the best possible and that the inequality is strict unless \(v\equiv 0\), that is 
\[
\inf_{v\in V}\frac{\int_0^\infty \abs{s^{\alpha}v'}^p}{\int_0^\infty \abs{s^{\alpha-1}v}^p}=\abs{1-\alpha-\frac1p}^p,
\]
moreover, no extremal function exits (here \(V\) denotes the closure under \(\norm{s^av'}_{L^p(0,\infty)}\) of either \(C^\infty(\RR)\) with \(v(0)=0\) when \(\alpha<1-\frac1p\), or \(C^\infty_0(\RR)\) when \(\alpha>1-\frac1p\)).

As a direct consequence of \eqref{hardy-ineq} we obtain the following
\begin{lemma}\label{hardy-one}
Suppose that \(A\in\RR^N\) with \(a_i\geq 0\) and \(a_{i_0}\neq 1-\frac1p\) for some \(i_0\in\set{1,\ldots, N}\). If \(u\in D^{1,p,A}(\Omega)\setminus\set{0}\), then
\[
\int_\Omega \abs{x^{A-e_{i_0}}u}^p<\abs{\frac{p}{p(1-a_{i_0})-1}}^p\int_\Omega \abs{x^A\partial_{x_{i_0}}u}^p\leq \abs{\frac{p}{p(1-a_{i_0})-1}}^p\int_\Omega \abs{x^A\nabla u}^p.
\]
\end{lemma}

A direct corollary of this lemma is that 
\[
S_{p,A,A-e_{i_0}}\geq \abs{1-a_{i_0}-\frac1p}^p,
\]
but in fact we have the last part of \cref{thm3}, that is

\begin{proposition}\label{prop-har1} If \(a_i\neq 1-\frac1p\) then
\[
S_{p,A,A-e_{i}}=\abs{1-a_{i}-\frac1p}^p,
\]
and it is not achieved.
\end{proposition}

\begin{proof}
It is enough to prove the result for \(i=1\).
Consider
\begin{gather*}
\tilde \Omega=(\RR_+)^{k-1}\times\RR^{N-k}\\
\tilde A=(a_2,\ldots,a_N)\in\RR^{N-1}\\
\end{gather*}
and let \(\rho\in C^\infty_c(\tilde \Omega)\), \(\sigma:\RR_+\to\RR_+\) to be chosen, and define \(u(x)=\sigma(x_1)\rho(\zeta)\), where \(x=(x_1,\zeta)\in\RR_+\times\tilde\Omega\). In order to ease the notation we make the following definitions
\begin{gather*}
I_1=\int_{\tilde\Omega}\abs{\zeta^{\tilde A}\rho(\zeta)}^p,\quad I_2=\int_{\tilde\Omega}\abs{\zeta^{\tilde A}\nabla \rho(\zeta)}^p,\\
J_1=\int_0^\infty\abs{x_1^{a_1}\sigma'(x_1)}^p,\quad J_2=\int_0^\infty\abs{x_1^{a_1}\sigma(x_1)}^p,\\
J_3=\int_0^\infty\abs{x_1^{a_1-1}\sigma(x_1)}^p,
\end{gather*}
and we fix \(\rho\not\equiv 0\) so that \(\frac{I_2}{I_1}=C>0\). With the help of the above notation, Tonelli's theorem, and \cref{calc-lemma}, we have
\begin{align*}
\int_{\Omega}\abs{x^A\nabla u}^p&=\int_{\Omega}\abs{x_1^{a_1}\sigma'(x_1)\zeta^{\tilde A}\rho(\zeta)e_1+x_1^{a_1}\sigma(x_1)\zeta^{\tilde A}\nabla\rho(\zeta)}^p\\
&\leq I_1J_1+I_2J_2+C_p\spt{(I_1J_1)^{1-\frac1p}(I_2J_2)^{\frac1p}+(I_1J_1)^{\frac1p}(I_2J_2)^{1-\frac1p}}
\end{align*}
and
\[
\int_{\Omega}\abs{x^{A-e_1}u}^p=I_1J_3,
\]
therefore
\begin{align*}
S_{p,A,A-e_1}&\leq \frac{\int_{\Omega}\abs{x^{A}\nabla u}^p}{\int_{\Omega}\abs{x^{A-e_1}u}^p}\\
&\leq \frac{J_1}{J_3}+\frac{I_2}{I_1}\cdot\frac{J_2}{J_3}+C_p\spt{\pt{\frac{J_1}{J_3}}^{\frac1p}\pt{\frac{I_2}{I_1}\cdot\frac{J_2}{J_3}}^{1-\frac1p}+\pt{\frac{J_1}{J_3}}^{1-\frac1p}\pt{\frac{I_2}{I_1}\cdot\frac{J_2}{J_3}}^{\frac1p}},
\end{align*}
and because \(\frac{I_2}{I_1}=C>0\) we obtain
\[
S_{p,A,A-e_1}\leq \frac{J_1}{J_3}+C_p\spt{\frac{J_2}{J_3}+\pt{\frac{J_1}{J_3}}^{\frac1p}\pt{\frac{J_2}{J_3}}^{1-\frac1p}+\pt{\frac{J_1}{J_3}}^{1-\frac1p}\pt{\frac{J_2}{J_3}}^{\frac1p}}.
\]
We claim that if we chose \(\sigma=\sigma_\epsilon\) appropriately, then for small \(\epsilon>0\) one has \(\frac{J_1}{J_3}=\text{constant}\) and \(\frac{J_2}{J_3}=O(\epsilon^p)\). Indeed, since \(a_1\neq 1-\frac1p\) we can select \(\gamma\neq 0\) such that \(\gamma>1-a_1-\frac1p\) and we can define
\[
\sigma(s)=\begin{dcases}
s^\gamma&\text{if } s\leq\epsilon,\\
\epsilon^{\gamma-1}\pt{2\epsilon-s}&\text{if }\epsilon<s<2\epsilon,\\
0&\text{if }s>2\epsilon,
\end{dcases}
\]
which satisfies
\[
\sigma'(s)=\begin{dcases}
\gamma s^{\gamma-1}&\text{if } s\leq\epsilon,\\
-\epsilon^{\gamma-1}&\text{if }\epsilon<s<2\epsilon,\\
0&\text{if }s>2\epsilon,
\end{dcases}
\]
and a direct computations tell us that
\begin{gather*}
J_1=\int_0^\infty\abs{x_1^{a_1}\sigma'(x_1)}^p=\pt{\frac{\abs{\gamma}^p}{(a_1+\gamma-1)p+1}+\frac{2^{a_1p+1}-1}{a_1p+1}}\epsilon^{(a_1+\gamma-1)p+1},\\
J_2=\int_0^\infty\abs{x_1^{a_1}\sigma(x_1)}^p=\pt{\frac{1}{(a_1+\gamma)p+1}+\int_1^2s^{a_1p}(2-s)^p}\epsilon^{(a_1+\gamma)p+1},\\
J_3=\int_0^\infty\abs{x_1^{a_1-1}\sigma(x_1)}^p=\pt{\frac{1}{(a_1+\gamma-1)p+1}+\int_1^2s^{(a_1-1)p}(2-s)^p}\epsilon^{(a_1+\gamma-1)p+1},
\end{gather*}
therefore
\begin{gather*}
\frac{J_1}{J_3}=\frac{\int_0^\infty\abs{x_1^{a_1}\sigma'(x_1)}^p}{\int_0^\infty\abs{x_1^{a_1-1}\sigma(x_1)}^p}=\frac{\abs{\gamma}^p+\pt{(a_1+\gamma-1)p+1}\pt{\frac{2^{a_1p+1}-1}{a_1p+1}}}{1+\pt{(a_1+\gamma-1)p+1}\int_1^2s^{(a_1-1)p}(2-s)^p},\\
\frac{J_2}{J_3}=\frac{\int_0^\infty\abs{x_1^{a_1}\sigma(x_1)}^p}{\int_0^\infty\abs{x_1^{a_1-1}\sigma(x_1)}^p}=\frac{\pt{\frac{1}{(a_1+\gamma)p+1}+\int_1^2s^{a_1p}(2-s)^p}}{\pt{\frac{1}{(a_1+\gamma-1)p+1}+\int_1^2s^{(a_1-1)p}(2-s)^p}}\cdot\epsilon^p,
\end{gather*}
thus if \(\epsilon\to 0\) we obtain
\[
S_{p,A,A-e_1}\leq \frac{\abs{\gamma}^p+\pt{(a_1+\gamma-1)p+1}\pt{\frac{2^{a_1p-1}-1}{a_1p+1}}}{1+\pt{(a_1+\gamma-1)p+1}\int_1^2s^{(a_1-1)p}(2-s)^p},
\]
which holds for all \(\gamma>1-a_1-\frac1p\), hence by decreasing \(\gamma\) to \(1-a_1-\frac1p\) we obtain
\[
S_{p,A,A-e_1}\leq \abs{1-a_1-\frac1p}^p.
\]

But we already know that \(S_{p,A,A-e_1}\geq \abs{1-a_1-\frac1p}^p\) hence we must have equality. Moreover if we have \(S_{p,A,A-e_{1}}=\abs{1-a_{1}-\frac1p}^p\) then \eqref{HS-type-ineq} is not achieved. Indeed, if we argue by contradiction and we suppose we can find \(u\in D^{1,p,A}(\Omega)\setminus\set{0}\) satisfying 
\[
\abs{1-a_{1}-\frac1p}^p\int_\Omega \abs{x^{A-e_1}u}^p=\int_\Omega \abs{x^A\nabla u}^p\geq \int_\Omega \abs{x^A\partial_{x_1}u}^p,
\]
then for \(\zeta=(x_2,\ldots,x_N)\), \(\tilde A=(a_2,\ldots,a_N)\) and \(\tilde \Omega=(\RR_+)^{k-1}\times \RR^{N-k}\) we could define \(v:\RR_+\to\RR_+\) as
\[
v(s)=\pt{\int_{\tilde \Omega}\abs{\zeta^{\tilde A}u(s,\zeta)}^p\D \zeta}^{\frac1p}.
\]
A direct computations tells us that
\[
\int_0^\infty \abs{s^{a_1-1}v(s)}^p=\int_\Omega \abs{x^{A-e_1}u}^p,
\]
and since
\begin{align*}
\abs{v'(s)}&\leq \pt{\int_{\tilde \Omega}\abs{\zeta^{\tilde A}u(s,\zeta)}^p\D \zeta}^{\frac1p-1}\pt{\int_{\tilde \Omega}\abs{\zeta^{\tilde A}u(s,\zeta)}^{p-1}\abs{\zeta^{\tilde A}\partial_{x_1}u(s,\zeta)}\D \zeta}\\
&\leq \pt{\int_{\tilde \Omega}\abs{\zeta^{\tilde A}\partial_{x_1}u(s,\zeta)}^p\D \zeta}^{\frac1p}
\end{align*}
we can use \cref{hardy-one} to write
\begin{align*}
\abs{1-a_{1}-\frac1p}^p\int_0^\infty \abs{s^{a_1-1}v(s)}^p&<\int_0^\infty\abs{s^{a_1}v'(s)}^p\\
&\leq \int_\Omega \abs{x^{A}\partial_{x_1}u}^p\\
&\leq \int_\Omega \abs{x^{A}\nabla u}^p\\
&=\abs{1-a_{1}-\frac1p}^p\int_\Omega \abs{x^{A-e_1}u}^p\\
&=\abs{1-a_{1}-\frac1p}^p\int_0^\infty \abs{s^{a_1-1}v(s)}^p,
\end{align*}
which is impossible due to the non existence of extremals for the classical one dimensional Hardy inequality.
\end{proof}

For the general case \(A,B\) satisfying \eqref{ab-rest} and in addition \(a-b=1\) (so that \(q=p\)) and that \(a_i\neq 1-\frac1p\) whenever \(a_i\neq b_i\), then, if we understand that if \(0^0=1\) (to allow for \(a_i= 1-\frac1p\) if the respective \(b_i=a_i\)), we obtain \eqref{thm3-esti} from \cref{thm3}, that is
\[
S_{p,A,B}\geq \prod_{i=1}^N\abs{1-a_i-\frac1p}^{(a_i-b_i)p},
\]
however, we do not know whether \(\prod_{i=1}^N\abs{1-a_i-\frac1p}^{(a_i-b_i)p}\) is the best constant or not, nor if the best constant is achieved or not.

Establishing \eqref{thm3-esti} is quite simple just by using Hölder's inequality appropriately. To ease the notation, suppose that there is \(1<l\leq k\) such that \(a_i\neq b_i\) for all \(i\in\set{1,\ldots,l}\) and that \(a_i=b_i\) if \(i\in\set{l+1,\ldots,k}\), then if we recall that \(\sum_{i=1}^l(a_i-b_i)=1\)
\begin{align*}
\int_{(\RR_+)^l} \abs{x_1^{b_1}\cdot\ldots\cdot x_l^{b_l}u}^p&=\int_\Omega \prod_{i=1}^l\abs{\frac{x_1^{a_1}\cdot\ldots\cdot x_l^{a_l}}{x_i}u}^{(a_i-b_i)p}\\
&\leq \prod_{i=1}^l\pt{\int_{(\RR_+)^l} \abs{\frac{x_1^{a_1}\cdot\ldots\cdot x_l^{a_l}}{x_i}u}^{p}}^{(a_i-b_i)}\\
&\leq \prod_{i=1}^l\pt{\abs{\frac{p}{p(1-a_{i})-1}}^p\int_{(\RR_+)^l} \abs{x_1^{a_1}\cdot\ldots\cdot x_l^{a_l}\partial_{x_i}u}^{p}}^{(a_i-b_i)}\\
&\leq \prod_{i=1}^l\pt{\abs{\frac{p}{p(1-a_{i})-1}}^p}^{(a_i-b_i)}\int_{(\RR_+)^l} \abs{x_1^{a_1}\cdot\ldots\cdot x_l^{a_l}\nabla u}^{p}\\
\end{align*}
from where we deduce \eqref{thm3-esti} after multiplying both sides of the resulting inequality by \(x_{l+1}^{pa_{l+1}}\cdot\ldots\cdot x_k^{pa_k}\) and integrating over the remaining variables.

\begin{remark}
Even though Hölder's inequality is an optimal inequality with best constant equal to \(1\), and that we do have the best constant for the case \(B=A-e_i\) in \eqref{HS-type-ineq}, we cannot conclude that the consecutive usage of both inequalities yield an optimal inequality.

One thing that prevents us to yield such a conclusion is that the optimizing sequences we constructed in the proof of \cref{prop-har1} have, for small \(\epsilon>0\), disjoint supports, and Hölder's inequality is certainly not optimal for such class of functions.
\end{remark}

\appendix

\section{Some measure theoretic results}\label{mlemms}

We recall \cref{measu-lem}:

\measulema*

This lemma and its proof can be found, for instance, in \cite[Lemma 1.2]{Lions1985}, but we include it here for the reader's convenience.

\begin{proof}
By a density argument, it is easily deduced that \eqref{condnumu} implies 
\[
\nu(A)^{\frac{1}q}\leq C_0\mu(A)^{\frac1p},\qquad\forall\, A\text{ Borel measurable in }\overline{\Omega}.
\]
Thus \(\nu \ll \mu\) and the Radon-Nykodym theorem (see for instance \cite[Theorem B, p. 128]{Halmos1974}) tells us that there exists \(f\in L^1(\mu)\) such that \(\nu =f\mu\). Additionally, thanks to the Lebesgue decomposition theorem (\cite[Theorem C, p. 134]{Halmos1974}) one can write
\[
\mu= g\nu+\sigma
\]
where \(g\in L^1(\nu)\) and \(\sigma\perp \nu\), that is, the support of \(\nu\) and \(\sigma\) are disjoint in \(\overline{\Omega}\).

Suppose firstly that \(\sigma=0\) and for each \(k\in \NN\) consider \(\nu_k=g^{t}\chi_{\set{g\leq k}}\nu\), where \(t=\frac{q}{q-p}\). Observe that for \(\psi\) any Borel measurable function one can consider \(\varphi=g^{\frac{1}{q-p}}\chi_{\set{g\leq k}}\psi\) in \eqref{condnumu}, using a density argument, to obtain
\[
\pt{\int_{\Omega}\abs{\psi}^q\D \nu_k}^{\frac1q}\leq C_0\pt{\int_{\Omega}\abs{\psi}^p\D\nu_k}^\frac1p\qquad\forall\,\psi\text{ Borel measurable,}
\]
hence we deduce that for given \(A\subseteq\overline{\Omega}\) Borel measurable
\[
\nu_k(A)^{\frac1q}\leq C_0\nu_k(A)^{\frac1p}.
\]
Therefore there are only two possibilities, either
\[
\nu_k(A)=0
\]
or there exists \(\delta>0\) such that
\[
\nu_k(A)\geq \delta.
\]
Since for every \(x\in\overline{\Omega}\) we have \(\set{x}=\overline{\Omega}\cap\bigcap\limits_{r>0}B(x,r)\), and recalling that the measures are finite, we conclude that
\[
\nu_k(\set{x})=\lim_{r\to0}\nu_k\pt{\overline{\Omega}\cap\bigcap\limits_{r>0}B(x,r)},
\]
that is, either \(\nu_k(\set{x})\geq \delta\) or there exists \(r(x)>0\) such that \(\nu_k\pt{\overline{\Omega}\cap B(x,r(x))}=0\). Since \(\nu_k\) is finite, there can only be a finite number of \(x\in\overline{\Omega}\) such that \(\nu_k(\set{x})\geq \delta\). Denote by \(\set{x_j}_{j\in J_k}\) such collection, and observe that if \(K\) is a compact subset of \(\overline{\Omega}\setminus \set{x_j}_{j\in J_k}\) then
\[
K\subseteq \bigcup_{x\in \overline{\Omega}\setminus \set{x_j}_{j\in J_k}} \overline{\Omega}\cap B(x,r(x))
\]
where by compactness one can suppose the union to be finite. Hence by sub-additivity we conclude that \(\nu_k(K)=0\), hence \(\nu_k\) is supported exactly on \(\set{x_j}_{j\in J_k}\) and
\[
\nu_k=\sum_{j\in J_k}\nu_{j,k}\delta_{x_j}.
\]
Finally, by taking the limit \(k\to\infty\) we conclude that
\[
\nu=\sum_{j\in J}\nu_j\delta_{x_j}
\]
for some set \(J\subseteq \NN\). Additionally, from \eqref{condnumu} we deduce that
\[
\nu_j^{\frac1q}=\nu(\set{x_j})^{\frac1q}\leq C_0\mu(\set{x_j})^{\frac1p}=C_0\mu_j^{\frac1p}.
\]

If \(\sigma\neq 0\), then we can consider \(\tilde{\mu}=g\nu\) and the previous argument tells us that
\[
\nu(\set{x_j})^{\frac1q}\leq C_0\tilde \mu(\set{x_j})^{\frac1p}=C_0\mu(\set{x_j})^{\frac1p}.
\]
as \(\sigma(\set{x_j})=0\), thus we conclude that
\[
\mu=\sigma + \sum_{j\in J}\mu_j\delta_{x_j}
\]
where \(\mu_j\geq C_0^{-p}\nu_j^{\frac{p}q}\).

For the last part of the lemma, we see that if \(\nu(\overline\Omega)^{\frac1q}\geq C_0\mu(\overline{\Omega})^{\frac1p}\) then in fact \(\nu(\overline\Omega)^{\frac1q}= C_0\mu(\overline{\Omega})^{\frac1p}\), and from \eqref{condnumu} and Hölder's inequality we obtain
\[
\pt{\int_{\Omega}\abs{\varphi}^q\D\nu}^{\frac1q}\leq C_0\pt{\int_{\Omega}\abs{\varphi}^q\D\mu}^{\frac1q}\mu(\overline{\Omega})^{\frac{p-q}{pq}}\qquad\forall\,\varphi\text{ Borel measurable}.
\]
In particular, since \(\nu=f\mu\) we conclude that \(f\leq \gamma:=C_0^{q}\mu(\overline{\Omega})^{\frac{q-p}p}\). We claim that in fact \(f=\gamma\) \(\mu\)-a.e. as if it not the case, then one could write
\begin{align*}
\gamma\mu(\overline{\Omega})&=C_0^{q}\mu(\overline{\Omega})^{\frac{q}p}\\
&=\nu(\overline{\Omega})\\
&=\int_{\overline{\Omega}}f\D\mu\\
&=\int_{\overline{\Omega}\cap\set{f<\gamma}}f\D\mu+\int_{\overline{\Omega}\cap\set{f=\gamma}}f\D\mu\\
&<\gamma\mu(\overline{\Omega}\cap\set{f<\gamma})+\gamma\mu(\overline{\Omega}\cap\set{f=\gamma})\\
&=\gamma\mu(\overline{\Omega})
\end{align*}
a contradiction. Therefore \(\nu=\gamma\mu=C_0^{q}\mu(\overline{\Omega})^{\frac{q-p}p}\mu\) and \eqref{condnumu} becomes
\[
\nu(\overline{\Omega})^{\frac{q-p}{pq}}\pt{\int_{\Omega}\abs{\varphi}^q\D \nu}^{\frac1q}\leq \pt{\int_{\Omega}\abs{\varphi}^p\D\nu}^\frac1p\qquad\forall\,\varphi\text{ Borel measurable}.
\]
Now, for \(\alpha_j\geq 0\), we can consider \(\varphi\) so that \(\varphi(x_j)=\alpha_j\) and obtain
\[
\pt{\sum_{j\in J}\alpha_j^q\nu_j}^{\frac1q}\cdot\pt{\sum_{j\in J}\nu_j}^{\frac{q-p}{pq}}\leq \pt{\sum_{j\in J}\alpha_j^p\nu_j}^{\frac1p},
\]
but Hölder's inequality tells us that the reverse inequality also holds, that is
\[
\pt{\sum_{j\in J}\alpha_j^p\nu_j}^{\frac1p}\leq \pt{\sum_{j\in J}\alpha_j^q\nu_j}^{\frac1q}\cdot\pt{\sum_{j\in J}\nu_j}^{\frac{q-p}{pq}}.
\]
Since equality can only occur if \(\alpha_j=\lambda \nu j\) or \(\abs{J}\leq 1\), the fact that \(\alpha_j\geq 0\) are arbitrary tells us that the only possibility is that \(\abs{J}\leq 1\) and that
\[
\nu=\nu_0\delta_{x_0}
\]
for some \(\nu_0\geq 0\). The proof is now completed.
\end{proof}

And finally, we recall \cref{rem_lim}:

\measulemb*

\begin{proof}
First we prove (\cref{lem-cc1}). Let \(\epsilon>0\), since \(f\in L^1\) we have \(Q(\lambda)\leq \int_\Omega\abs{f}<\infty\) thus we can find \(\xi_0\in\RR^{N-k}\) such that
\[
Q(\lambda)\leq \epsilon+\int_{\Omega_{\lambda}(\xi_0)} \abs{f}.
\]
Additionally there exists \(R>0\) such that
\[
\int_{\Omega_{\lambda}(\xi_0)} \abs{f}\leq \epsilon+ \int_{\Omega_{\lambda}(\xi_0)\cap B_R} \abs{f}.
\]
Finally, since \(\abs{\Omega_{\lambda}(\xi_0)\cap B_R}\sublim\limits_{\lambda\to0}0\) we can find \(\lambda>0\) small enough such that
\[
\int_{\Omega_{\lambda}(\xi_0)\cap B_R} \abs{f}\leq \epsilon,
\]
and (\cref{lem-cc1}) is proved.
	
For (\cref{lem-cc2}), just notice that if \(\lambda\) tends to \(\infty\) then the function \(\abs{f}\chi_{\Omega_{\lambda}(\xi)}\) tends to \(\abs{f}\chi_{\Omega}\) a.e. and the result follows from the Lebesgue's dominated convergence theorem.
	
To see that \(Q\) is continuous, observe that \(Q\) is non decreasing, and since for each \(\xi\) the map \(\lambda\to \int_{\Omega_{\lambda}(\xi)} \abs{f}\) is continuous, we deduce that \(Q\) is lower semi-continuous. To prove the continuity of \(Q\) we argue by contradiction and we suppose that there exists \(\epsilon>0\) and a sequence \((\lambda_n)\) such that
\[
Q(\lambda)-Q(\lambda_0)\geq \epsilon,\quad \forall\, \lambda_n\to \lambda_0^+.
\]
By the definition of \(Q(\lambda)\) we can find \(\xi_n\in\RR^{N-k}\) such that
\[
\frac{\epsilon}2\leq \int_{\Omega_{\lambda_n}(\xi_n)} \abs{f}-\int_{\Omega_{\lambda_0}(\xi_n)}\abs{f},
\]
and as before, we can find \(R>0\) such that
\[
\frac{\epsilon}4\leq \int_{\Omega_{\lambda}(\xi_n)\cap B_R(0,\xi_n)} \abs{f}-\int_{\Omega_{\lambda_0}(\xi_n)\cap B_R(0,\xi_n)}\abs{f},
\]
and the contradiction follows from the dominated convergence theorem because
\[
\abs{\pt{\Omega_{\lambda}(\xi_n)\cap B_R(0,\xi_n)}\setminus \pt{\Omega_{\lambda_0}(\xi_n)\cap B_R(0,\xi_n)}}=\abs{\pt{\Omega_{\lambda}(0)\cap B_R}\setminus \pt{\Omega_{\lambda_0}(0)\cap B_R}}\sublim_{\lambda\to\lambda_0}0.
\]
	
Finally, we claim that
\[
\int_{\Omega_{\lambda}(\xi)} \abs{f}\sublim_{\abs{\xi}\to\infty}0.
\]
Indeed, let \(\epsilon>0\) and take \(R>0\) such that
\[
\int_{\Omega_{\lambda}(\xi)} \abs{f}\leq\epsilon +\int_{\Omega_{\lambda}(\xi)\cap B_R} \abs{f},
\]
then it is easy to see that if \(\abs{\xi}>R+\lambda\) then \(\Omega_{\lambda}(\xi)\subseteq B_R^c\), thus \(\Omega_{\lambda}(\xi)\cap B_R=\varnothing\) and we obtain
\[
\int_{\Omega_{\lambda}(\xi)} \abs{f}\leq\epsilon \quad\forall\,\abs{\xi}>R+\abs{\lambda}.
\]
Hence (\cref{lem-cc4}) follows from the above claim and the continuity of the map \(\xi\mapsto \int_{\Omega_{\lambda}(\xi)} \abs{f}\).
	
\end{proof}

\section*{Acknowledgements}

This research has been partially funded by FONDECYT Regular 1180516.

\bibliographystyle{elsarticle-num}

\clearpage
\phantomsection
\section*{Corrigendum and addendum}\label{corrigendum}

\noindent Hernán Castro. \emph{Current email address:} \texttt{hcastro@utalca.cl}

\medskip
\setcounter{equation}{23}
\renewcommand{\theequation}{\arabic{equation}}

The proof of \cref{thm1}, on the existence of extremals, is not complete: the concentration-compactness lemma used there (\cref{cc-lemma}) does not account for the mass that escapes to infinity along the faces of the domain \((\RR_+)^k\times\RR^{N-k}\). In this part we show that for \(p=2\) the best constant is not attained if \(a_j=b_j\geq1\) for some \(j\), so \cref{thm1} and the existence assertion of \cref{thm2} (i) do not hold as stated when \(k\geq2\), and we prove a corrected version of \cref{thm1}. In particular, \cref{thm1} holds as stated if \(k=1\), and its part (i), the subcritical range, holds if \(a_i>b_i\) for all \(i\).

\subsection*{The results}

We use the notation of the article: \(N\geq3\) and \(1\leq k\leq N\) are integers, \(\Omega=(\RR_+)^k\times\RR^{N-k}\), the vectors \(A\) and \(B\) satisfy \eqref{ab-rest}, the exponent \(q\) is given by \eqref{crit-exp}, and \(S_{p,A,B}(\Omega)\) is defined in \eqref{best-const}. In addition we assume throughout that \(1<p<N\). Under \eqref{ab-rest} we have \(p\leq q\leq\frac{Np}{N-p}\), and \(q=\frac{Np}{N-p}\) if and only if \(A=B\). As in \cref{thm1}, \(S_p\) denotes the best constant of the Sobolev inequality in \(\RR^N\).

The proof of \cref{thm1} relies on \cref{cc-lemma}, in which the loss of mass at infinity of a minimizing sequence is measured only in the sets \([R,\infty)^N\), and on a normalization of the sequence in sets that are unbounded when \(k\geq2\). The mass that goes to infinity inside \(\Omega\setminus[R,\infty)^N\), for instance along one of the faces \(\set{x_i=0}\), is not taken into account; the details are given \hyperref[sec:gap]{below}. The question we address in this part is the following: for which \(A\) and \(B\) is \(S_{p,A,B}(\Omega)\) attained?

In order to state the results we need some notation. Let \(e_1,\dots,e_N\) be the canonical basis of \(\RR^N\), and to ease the notation we suppose, after relabeling the variables \(x_1,\dots,x_k\), that there is \(m\in\set{1,\dots,k+1}\) such that
\[
  a_i>b_i\quad\text{for }1\leq i<m\qquad\text{and}\qquad a_i=b_i\quad\text{for }m\leq i\leq k,
\]
and we write
\[
  I_0=\set{m,m+1,\dots,k}.
\]
Thus \(I_0=\varnothing\) if \(m=k+1\), and \(I_0=\set{1,\dots,k}\) if and only if \(A=B\). For \(j\in I_0\) we define
\[
  \hat A_j=A-a_je_j,\qquad\hat B_j=B-b_je_j,\qquad\hat\Omega_j=\set{x\in\RR^N:\ x_i>0\text{ for all }i\in\set{1,\dots,k}\setminus\set{j}},
\]
and
\[
  S_{p,\hat A_j,\hat B_j}(\hat\Omega_j)=\inf\set{\int_{\hat\Omega_j}\abs{x^{\hat A_j}\nabla u}^p\D x:\ u\in D^{1,p,\hat A_j}(\hat\Omega_j),\ \int_{\hat\Omega_j}\abs{x^{\hat B_j}u}^q\D x=1},
\]
with \(q\) given by \eqref{crit-exp} and \(D^{1,p,\hat A_j}(\hat\Omega_j)\) the completion of \(C_c^\infty(\hat\Omega_j)\) with the norm \(\pt{\int_{\hat\Omega_j}\abs{x^{\hat A_j}\nabla u}^p\D x}^{1/p}\). Thus the weights \(x^{\hat A_j}\) and \(x^{\hat B_j}\) do not depend on the variable \(x_j\), which ranges over \(\RR\) in \(\hat\Omega_j\supseteq\Omega\). After moving \(x_j\) to the last position we have
\[
  \hat A_j=(a_1,\dots,a_{j-1},a_{j+1},\dots,a_k,0)\in\RR^{k-1}\times\RR^{N-k+1},\qquad\hat\Omega_j=(\RR_+)^{k-1}\times\RR^{N-k+1},
\]
and similarly for \(\hat B_j\), so \(S_{p,\hat A_j,\hat B_j}(\hat\Omega_j)\) is the constant \eqref{best-const} with \(k-1\) instead of \(k\), and with the same exponent \(q\) because \(a-b\) does not change. If \(k=1\) and \(A=B\), then \(S_{p,\hat A_1,\hat A_1}(\hat\Omega_1)=S_p\).

\begin{thmx}\label{thm:A}
  Let \(p=2\), let \(A,B\) satisfy \eqref{ab-rest} with \(2<q\), and suppose that \(a_j\geq1\) for some \(j\in I_0\). Then
  \[
    S_{2,A,B}(\Omega)=S_{2,\hat A_j,\hat B_j}(\hat\Omega_j),
  \]
  and \(S_{2,A,B}(\Omega)\) is not attained in \(D^{1,2,A}(\Omega)\).
\end{thmx}

\begin{thmx}\label{thm:B}
  Let \(A,B\) satisfy \eqref{ab-rest} with \(p<q\). Then
  \[
    S_{p,A,B}(\Omega)\leq S_{p,\hat A_j,\hat B_j}(\hat\Omega_j)\qquad\text{for every }j\in I_0.
  \]
  If
  \begin{equation}\label{eq:strict}
    S_{p,A,B}(\Omega)<S_{p,\hat A_j,\hat B_j}(\hat\Omega_j)\qquad\text{for every }j\in I_0,
  \end{equation}
  then \(S_{p,A,B}(\Omega)\) is attained in \(D^{1,p,A}(\Omega)\).
\end{thmx}

\begin{corx}\label{cor:C}
  Let \(A,B\) satisfy \eqref{ab-rest} with \(p<q\).
  \begin{enumerate}[(a)]
    \item\label{cor:C-a} If \(a_i>b_i\) for all \(i\in\set{1,\dots,k}\), then \(S_{p,A,B}(\Omega)\) is attained in \(D^{1,p,A}(\Omega)\).
    \item\label{cor:C-b} If \(k=1\), then \(S_{p,A,B}(\Omega)\) is attained in \(D^{1,p,A}(\Omega)\) if either \(q<\frac{Np}{N-p}\), or \(q=\frac{Np}{N-p}\) and \(S_{p,A,A}(\Omega)<S_p\).
    \item\label{cor:C-c} If \(p=2\), \(N\geq4\) and \(A=B\), then \(S_{2,A,A}(\Omega)<S_2\) if and only if \(a_i<1\) for some \(i\).
    \item\label{cor:C-d} If \(p=2\), \(A=B\) and \(a_i\geq1\) for some \(i\), then \(S_{2,A,A}(\Omega)\) is not attained in \(D^{1,2,A}(\Omega)\). If \(p=2\), \(N\geq4\), \(k=1\), \(A=B\) and \(0<a_1<1\), then \(S_{2,A,A}(\Omega)\) is attained in \(D^{1,2,A}(\Omega)\).
  \end{enumerate}
\end{corx}

\begin{remark}\label{rem:main}
  \begin{enumerate}[(a)]
    \item\label{rem:main-examples} By \cref{thm:A}, the conclusion of \cref{thm1} (i) does not hold if \(p=2\), \(2<q<\frac{2N}{N-2}\) and \(a_j\geq1\) for some \(j\in I_0\). Such \(A\) and \(B\) exist for every \(k\geq2\); for instance, if \(k=2\), the conditions \eqref{ab-rest} and \(2<q<\frac{2N}{N-2}\) are satisfied by
    \[
      A=(a_1,a_2,0),\qquad B=(b_1,a_2,0)\qquad\text{with}\qquad a_2\geq1,\qquad b_1\geq0,\qquad0<a_1-b_1<1.
    \]
    Also, the assertion ``extremals do exist'' of \cref{thm2} (i) does not hold if \(a_j\geq1\) for some \(j\), which is compatible with the assumption \(\sum_ia_i(1-a_i)>0\) of that theorem when \(k\geq2\); for instance, if \(k=2\), for
    \[
      A=B=(a_1,a_2,0)\qquad\text{with}\qquad0<a_1<1\leq a_2\qquad\text{and}\qquad a_1(1-a_1)>a_2(a_2-1).
    \]
    In both examples the proof of \cref{thm:A} below gives minimizing sequences that go to infinity in the direction \(e_2\), parallel to the face \(\set{x_1=0}\).
    \item \Cref{cor:C} (\ref{cor:C-a}) and (\ref{cor:C-b}) give the part of \cref{thm1} that we are able to prove without further assumptions: the theorem holds as stated if \(k=1\), and part (i) holds if \(a_i>b_i\) for all \(i\). Part (ii) is the case \(A=B\), in which \(I_0=\set{1,\dots,k}\). Since \(S_{p,\hat A_j,\hat A_j}(\hat\Omega_j)\leq S_p\) by \cref{prop-Sp}, with equality if \(k=1\), the condition \eqref{eq:strict} implies the assumption \(S_{p,A,A}(\Omega)<S_p\) of \cref{thm1} (ii), and it is the same assumption if \(k=1\).
    \item In \cref{thm2}, the inequality \(S_{2,A,A}(\Omega)<S_2\) of part (i) and part (ii) are correct, and their proofs do not use \cref{thm1}. \Cref{cor:C} (\ref{cor:C-c}) and (\ref{cor:C-d}) answer the question about ``mixtures'' in \cref{rem-mixtures}: for \(N\geq4\), the inequality \(S_{2,A,A}(\Omega)<S_2\) holds if and only if \(a_i<1\) for some \(i\), and there are no extremals as soon as \(a_i\geq1\) for some \(i\). In particular the sign of \(\sum_ia_i(1-a_i)\) does not decide either question.
    \item The remaining results of the article, that is, \cref{thm3} and Propositions 1 to 4, do not depend on \cref{cc-lemma} nor on \cref{thm1}.
    \item\label{rem:main-open} We do not know for which \(A,B\) with \(I_0\neq\varnothing\) the condition \eqref{eq:strict} holds, except for the cases covered by \cref{thm:A} and \cref{cor:C}. In particular, the existence of extremals remains open for \(p=2\), \(A=B\), \(k\geq2\) and \(0<a_i<1\) for all \(i\). We also do not know if \cref{thm:A} holds for \(p\neq2\); its proof uses the identity \eqref{eq:peel-identity} below.
    \item The weights of Cabré and Ros-Oton \cite{CR-O2013-2} correspond to \(Bq=Ap\), for which \(b_i=\frac pqa_i<a_i\) for all \(i\), so \cref{cor:C} (\ref{cor:C-a}) applies to \(S_{p,A,B}(\Omega)\). We recall that \eqref{best-const} is defined in the completion of \(C_c^\infty(\Omega)\), whereas the functions considered in \cite{CR-O2013-2} need not vanish on \(\partial\Omega\). We take the opportunity to correct a sentence in the Introduction, where it is said that the proof in \cite{CR-O2013-2} gives a complete characterization of the extremals: in \cite{CR-O2013-2} the best constant and extremal functions are obtained, and it is said that it is not known if these are all the extremal functions, except when all the exponents of the weight are integers.
  \end{enumerate}
\end{remark}

Unless otherwise stated, the integrals are taken with respect to the Lebesgue measure, and in this part \(B_r(x)\) denotes the ball \(B(x,r)\).

\phantomsection
\subsection*{The proof of Theorem 1}\label{sec:gap}

Let \((u_n)\) be a sequence as in \cref{cc-lemma}, with \(\mu\), \(\nu\), \(\mu_\infty\) and \(\nu_\infty\) defined there. Items (iii) and (iv) of that lemma state that
\begin{equation}\label{eq:lemma5}
  \limsup_{n\to\infty}\int_\Omega\abs{x^A\nabla u_n}^p=\int_\Omega\abs{x^A\nabla u}^p+\norm{\mu}+\mu_\infty,
  \qquad
  \limsup_{n\to\infty}\int_\Omega\abs{x^Bu_n}^q=\int_\Omega\abs{x^Bu}^q+\norm{\nu}+\nu_\infty.
\end{equation}
In the proof, the integrals are split with a function \(\varphi_R\) that is equal to \(1\) in \([R+1,\infty)^N\) and vanishes outside \((R,\infty)^N\), and the limits of \(\int_\Omega(1-\varphi_R)\abs{x^A\nabla u_n}^p\) and \(\int_\Omega(1-\varphi_R)\abs{x^Bu_n}^q\) as \(n\to\infty\) are computed with the weak convergence of the measures. However, \(1-\varphi_R=1\) in the unbounded set \(\Omega\setminus(R,\infty)^N\), so the weak convergence does not give these limits. The same occurs to the term \(o_n(1)\) in \eqref{esti22}, in the proof of item (ii) of the lemma, because \(\nabla\varphi_R\) does not have bounded support. The identities \eqref{eq:lemma5} do not hold in general: if \(k<N\), \(u_0\in C_c^\infty(\Omega)\setminus\set{0}\), \(e\in\RR^{N-k}\) is a unit vector and \(u_n(y,z)=u_0(y,z+ne)\), then \(u=0\), \(\mu=\nu=0\) and \(\mu_\infty=\nu_\infty=0\), but the left-hand sides of \eqref{eq:lemma5} do not vanish.

In the proof of \cref{thm1} the minimizing sequence is normalized by \eqref{assump1}, that is,
\[
  \sup_{\xi\in\RR^{N-k}}\int_{\Omega_1(\xi)}\abs{x^Bu_n}^q=\int_{\Omega_1(0)}\abs{x^Bu_n}^q=\frac12,
  \qquad\text{where}\quad
  \Omega_\lambda(\xi)=\set{(y,z)\in\Omega:\ \min_iy_i<\lambda,\ \abs{z-\xi}<\lambda}.
\]
This excludes the translations in the variable \(z\) of the previous example and the concentration at the points of \(\partial\Omega\). However, if \(k\geq2\) the set \(\Omega_1(0)\) is unbounded, and the normalization does not prevent the mass of \(\abs{x^Bu_n}^q\) from going to infinity inside \(\Omega_1(0)\), along the faces of \(\Omega\). Such mass is counted neither in \(\nu\) nor in \(\nu_\infty\). This is the behavior, as \(t\to\infty\), of the functions \(u_t\) used in the \hyperref[sec:proof-A]{proof of Theorem A} to prove that \(S\leq S'\).

Additionally, in the proof of \cref{cc-lemma} it is said that \(\abs{x^A\nabla u_n}^p\rightharpoonup\abs{x^A\nabla u}^p+\mu\) because \(u_n-u\rightharpoonup0\) in \(D^{1,p,A}(\Omega)\). This is true for \(p=2\), but for \(p\neq2\) it does not follow from the weak convergence. See \eqref{eq:lions} below.

\phantomsection
\subsection*{Proof of Theorem A}\label{sec:proof-A}

We write \(A'=\hat A_j\), \(B'=\hat B_j\), \(\Omega'=\hat\Omega_j\), \(S=S_{2,A,B}(\Omega)\) and \(S'=S_{2,A',B'}(\Omega')\). For \(u\in C_c^\infty(\Omega)\) let \(v=x_j^{a_j}u\in C_c^\infty(\Omega)\). Then \(x^Bu=x^{B'}v\), because \(a_j=b_j\), and \(x^A\nabla u=x^{A'}\pt{\nabla v-a_j\frac{v}{x_j}e_j}\). Integrating by parts in the variable \(x_j\), as in the proof of \cref{prop3}, we obtain
\begin{equation}\label{eq:peel-identity}
  \int_\Omega\abs{x^A\nabla u}^2\D x=\int_\Omega\abs{x^{A'}\nabla v}^2\D x+a_j(a_j-1)\int_\Omega\abs{\frac{x^{A'}v}{x_j}}^2\D x.
\end{equation}
Since \(a_j\geq1\) and \(C_c^\infty(\Omega)\subseteq C_c^\infty(\Omega')\), this gives \(S\geq S'\). Conversely, let \(v_0\in C_c^\infty(\Omega')\) and \(v_t(x)=v_0(x-te_j)\). The weights \(x^{A'}\) and \(x^{B'}\) do not depend on \(x_j\), and for \(t\) large we have \(v_t\in C_c^\infty(\Omega)\) and \(x_j\geq t/2\) in the support of \(v_t\). Using \(u_t=x_j^{-a_j}v_t\) in \eqref{eq:peel-identity} we get
\[
  S\leq\frac{\int_\Omega\abs{x^A\nabla u_t}^2}{\pt{\int_\Omega\abs{x^Bu_t}^q}^{\frac2q}}\leq\frac{\int_{\Omega'}\abs{x^{A'}\nabla v_0}^2+\frac{4a_j(a_j-1)}{t^2}\int_{\Omega'}\abs{x^{A'}v_0}^2}{\pt{\int_{\Omega'}\abs{x^{B'}v_0}^q}^{\frac2q}},
\]
and letting \(t\to\infty\) we obtain \(S\leq S'\). Hence \(S=S'\).

Suppose now that \(u\in D^{1,2,A}(\Omega)\) attains \(S\), with \(\int_\Omega\abs{x^Bu}^q=1\), and let \(u_n\in C_c^\infty(\Omega)\) be such that \(u_n\to u\) in \(D^{1,2,A}(\Omega)\) and almost everywhere. Let \(v_n=x_j^{a_j}u_n\) and let \(v=x_j^{a_j}u\) in \(\Omega\), \(v=0\) in \(\Omega'\setminus\Omega\). By \eqref{eq:peel-identity} the sequence \((v_n)\) is bounded in \(D^{1,2,A'}(\Omega')\), and \(x^{B'}v_n=x^Bu_n\to x^Bu=x^{B'}v\) in \(L^q(\Omega)\) by \eqref{HS-type-ineq}. Therefore \(v\in D^{1,2,A'}(\Omega')\), \(\int_{\Omega'}\abs{x^{B'}v}^q=1\), \(v_n\rightharpoonup v\) in \(D^{1,2,A'}(\Omega')\), and by the weak lower semicontinuity of the norm and Fatou's lemma in \eqref{eq:peel-identity},
\begin{equation}\label{eq:peel-limit}
  S'\leq\int_{\Omega'}\abs{x^{A'}\nabla v}^2\D x+a_j(a_j-1)\int_\Omega\abs{\frac{x^{A'}v}{x_j}}^2\D x\leq\int_\Omega\abs{x^A\nabla u}^2\D x=S=S',
\end{equation}
where the first inequality holds because \(\int_{\Omega'}\lvert x^{A'}\nabla v\rvert^2\geq S'\) and \(a_j\geq1\). Hence \(\int_{\Omega'}\lvert x^{A'}\nabla v\rvert^2=S'\) and \(a_j(a_j-1)\int_\Omega\lvert x^{A'}v/x_j\rvert^2=0\).
If \(a_j>1\) this implies \(v=0\), a contradiction. If \(a_j=1\), then \(v\) is an extremal for \(S'\), and so is \(w=\abs{v}\). Hence
\[
  \int_{\Omega'}x^{2A'}\nabla w\cdot\nabla\varphi\D x=S'\int_{\Omega'}x^{qB'}w^{q-1}\varphi\D x\geq0\qquad\text{for all }\varphi\in C_c^\infty(\Omega'),\ \varphi\geq0.
\]
The weight \(x^{2A'}\) is bounded and bounded away from zero on the compact subsets of \(\Omega'\), and \(w\geq0\) vanishes in the open set \(\set{x\in\Omega':\ x_j<0}\). Since \(\Omega'\) is connected, the strong maximum principle (see Theorem 8.19 in D.~Gilbarg and N.~S.~Trudinger, \emph{Elliptic partial differential equations of second order}, Springer, 2001) gives \(w=0\) in \(\Omega'\), a contradiction. \qed

\phantomsection
\subsection*{Proof of Theorem B}\label{sec:proof-B}

\begin{lemma}\label{lem:critical}
  Let \(A,B\) satisfy \eqref{ab-rest}, and let \(j\in I_0\).
  \begin{enumerate}[(a)]
    \item\label{lem:critical-a} \(S_{p,A,B}(\Omega)\leq S_{p,\hat A_j,\hat B_j}(\hat\Omega_j)\).
    \item\label{lem:critical-b} Let \(x_0\in\overline\Omega\) be such that \(x_{0,j}>0\), and let \(0<r<x_{0,j}\). If \(u\in D^{1,p,A}(\Omega)\) vanishes outside \(B_r(x_0)\), then
    \[
      \int_\Omega\abs{x^A\nabla u}^p\D x\geq\pt{\frac{x_{0,j}-r}{x_{0,j}+r}}^{pa_j}S_{p,\hat A_j,\hat B_j}(\hat\Omega_j)\pt{\int_\Omega\abs{x^Bu}^q\D x}^{\frac pq}.
    \]
  \end{enumerate}
\end{lemma}

\begin{proof}
  We have \(x^A=x_j^{a_j}x^{\hat A_j}\) and \(x^B=x_j^{a_j}x^{\hat B_j}\) in \(\Omega\), because \(a_j=b_j\).

  (\ref{lem:critical-a}) Let \(v\in C_c^\infty(\hat\Omega_j)\) and \(v_t(x)=v(x-te_j)\). There exists \(c>0\) such that \(t-c\leq x_j\leq t+c\) in the support of \(v_t\), so \(v_t\in C_c^\infty(\Omega)\) for \(t>c\). Since \(x^{\hat A_j}\) and \(x^{\hat B_j}\) do not depend on \(x_j\), we obtain
  \[
    S_{p,A,B}(\Omega)\leq\frac{\int_\Omega\abs{x^A\nabla v_t}^p\D x}{\pt{\int_\Omega\abs{x^Bv_t}^q\D x}^{\frac pq}}\leq\pt{\frac{t+c}{t-c}}^{pa_j}\frac{\int_{\hat\Omega_j}\abs{x^{\hat A_j}\nabla v}^p\D x}{\pt{\int_{\hat\Omega_j}\abs{x^{\hat B_j}v}^q\D x}^{\frac pq}},
  \]
  and the result follows by letting \(t\to\infty\).

  (\ref{lem:critical-b}) In \(B_r(x_0)\) we have \(x_{0,j}-r\leq x_j\leq x_{0,j}+r\), and it is clear that \(u\in D^{1,p,\hat A_j}(\hat\Omega_j)\). Therefore
  \begin{align*}
    \int_\Omega\abs{x^A\nabla u}^p\D x&\geq(x_{0,j}-r)^{pa_j}\int_{\hat\Omega_j}\abs{x^{\hat A_j}\nabla u}^p\D x\\
    &\geq(x_{0,j}-r)^{pa_j}S_{p,\hat A_j,\hat B_j}(\hat\Omega_j)\pt{\int_{\hat\Omega_j}\abs{x^{\hat B_j}u}^q\D x}^{\frac pq}\\
    &\geq\pt{\frac{x_{0,j}-r}{x_{0,j}+r}}^{pa_j}S_{p,\hat A_j,\hat B_j}(\hat\Omega_j)\pt{\int_\Omega\abs{x^Bu}^q\D x}^{\frac pq}.\qedhere
  \end{align*}
\end{proof}

\begin{lemma}\label{lem:subcritical}
  Let \(A,B\) satisfy \eqref{ab-rest} with \(p<q\), and let \(x_0\in\overline\Omega\) be such that \(x_{0,i}>0\) for some \(i<m\). Then there exist \(r>0\), \(\tilde q>q\) and \(C>0\) such that
  \[
    \pt{\int_\Omega\abs{x^Bu}^{\tilde q}\D x}^{\frac1{\tilde q}}\leq C\pt{\int_\Omega\abs{x^A\nabla u}^p\D x}^{\frac1p}
  \]
  for all \(u\in D^{1,p,A}(\Omega)\) that vanish outside \(B_r(x_0)\).
\end{lemma}

\begin{proof}
  Let \(\tilde B=B+se_i\) with \(s>0\), and \(\tilde q=\frac{Np}{N-p(1+b-a)-ps}>q\). We have \(a_i-b_i>0\), and \(a_l-b_l<1\) for all \(l\) because \(q>p\). Since the remaining inequalities in \eqref{ab-rest} that involve \(b_i\) or \(q\) are strict, the pair \((A,\tilde B)\) satisfies the assumptions of \cite[Theorem 1]{Cas2016-2} if \(s\) is small, and \eqref{HS-type-ineq} holds for \((A,\tilde B)\) with the exponent \(\tilde q\). If \(2r<x_{0,i}\), then \(x^{\tilde B}=x^Bx_i^s\geq(x_{0,i}/2)^sx^B\) in \(B_r(x_0)\), and the result follows.
\end{proof}

We can now prove \cref{thm:B}. The first assertion is \cref{lem:critical} (\ref{lem:critical-a}). Assume \eqref{eq:strict}, write \(S=S_{p,A,B}(\Omega)\), and let \((u_n)\) be a minimizing sequence, that is, \(\int_\Omega\abs{x^Bu_n}^q=1\) and \(\int_\Omega\abs{x^A\nabla u_n}^p\to S\).

For \(\lambda>0\) let
\[
  Q_n(\lambda)=\sup_{\xi\in\RR^{N-k}}\int_{\Omega\cap B_\lambda((0,\xi))}\abs{x^Bu_n}^q,
\]
which is a continuous nondecreasing function satisfying \(Q_n(\lambda)\to0\) as \(\lambda\to0\) and \(Q_n(\lambda)\to1\) as \(\lambda\to\infty\) (compare \cref{rem_lim}). We choose \(\lambda_n\) such that \(Q_n(\lambda_n)=\frac12\) and \(\xi_n\) such that the integral over \(\Omega\cap B_{\lambda_n}((0,\xi_n))\) is at least \(\frac12-\frac1n\). Replacing \(u_n\) by \(\lambda_n^{\frac Np+a-1}u_n(\lambda_ny,\lambda_nz+\xi_n)\), which is again a minimizing sequence, we may assume that
\begin{equation}\label{eq:norm}
  \sup_{\xi\in\RR^{N-k}}\int_{\Omega\cap B_1((0,\xi))}\abs{x^Bu_n}^q=\frac12
  \qquad\text{and}\qquad
  \int_{\Omega\cap B_1(0)}\abs{x^Bu_n}^q\geq\frac12-\frac1n.
\end{equation}

Passing to a subsequence, \(u_n\rightharpoonup u\) in \(D^{1,p,A}(\Omega)\), \(u_n\to u\) almost everywhere by \cref{comp-lemma}, and there are bounded Borel measures \(\tilde\mu\), \(\tilde\nu\) in \(\overline\Omega\) such that
\[
  \int_\Omega\varphi\abs{x^A\nabla u_n}^p\to\int_{\overline\Omega}\varphi\D\tilde\mu
  \qquad\text{and}\qquad
  \int_\Omega\varphi\abs{x^Bu_n}^q\to\int_{\overline\Omega}\varphi\D\tilde\nu
  \qquad\text{for all }\varphi\in C_c(\RR^N).
\]
Let \(\psi_R\in C^\infty(\RR^N)\) with \(0\leq\psi_R\leq1\), \(\psi_R=0\) in \(B_R(0)\), \(\psi_R=1\) outside \(B_{2R}(0)\) and \(\abs{\nabla\psi_R}\leq2/R\). Since \(1-\psi_R\) has compact support, the limits
\[
  \mu_\infty=\lim_{R\to\infty}\lim_{n\to\infty}\int_\Omega\psi_R^p\abs{x^A\nabla u_n}^p
  \qquad\text{and}\qquad
  \nu_\infty=\lim_{R\to\infty}\lim_{n\to\infty}\int_\Omega\psi_R^q\abs{x^Bu_n}^q
\]
exist, and
\begin{equation}\label{eq:total}
  S=\tilde\mu(\overline\Omega)+\mu_\infty,\qquad1=\tilde\nu(\overline\Omega)+\nu_\infty.
\end{equation}

By the inequality \eqref{varphiineq}, which is proved in the first part of the proof of \cref{cc-lemma}, together with \cref{measu-lem} and the Brezis-Lieb lemma \cite{BreLieb1983}, there exist an at most countable set of points \(x_j\in\overline\Omega\) and numbers \(\nu_j>0\) such that
\[
  \tilde\nu=\abs{x^Bu}^q\D x+\sum_j\nu_j\delta_{x_j}.
\]
We claim that
\begin{equation}\label{eq:lions}
  \tilde\mu\geq\abs{x^A\nabla u}^p\D x+S\sum_j\nu_j^{\frac pq}\delta_{x_j}
  \qquad\text{and}\qquad
  \mu_\infty\geq S\nu_\infty^{\frac pq}.
\end{equation}
The inequality \(\tilde\mu\geq\abs{x^A\nabla u}^p\D x\) follows from the weak lower semicontinuity of the norm. Let \(\varphi\in C^\infty(\RR^N)\) be bounded with \(\nabla\varphi\) of compact support, and let \(\theta>0\). The inequality \eqref{HS-type-ineq} for \(\varphi u_n\) gives
\begin{equation}\label{eq:cutoff}
  S\pt{\int_\Omega\abs{\varphi}^q\abs{x^Bu_n}^q}^{\frac pq}\leq\int_\Omega\abs{x^A\nabla(\varphi u_n)}^p\leq(1+\theta)\int_\Omega\abs{\varphi}^p\abs{x^A\nabla u_n}^p+C_\theta\int_\Omega\abs{x^Au_n}^p\abs{\nabla\varphi}^p,
\end{equation}
and by \cref{comp-lemma} the last term converges to \(C_\theta\int_\Omega\abs{x^Au}^p\abs{\nabla\varphi}^p\) as \(n\to\infty\). For \(\varphi=\varphi_0\pt{(\,\cdot\,-x_j)/\delta}\) with \(\varphi_0\in C_c^\infty(B_2(0))\), \(0\leq\varphi_0\leq1\) and \(\varphi_0=1\) in \(B_1(0)\), we have
\[
  \int_\Omega\abs{x^Au}^p\abs{\nabla\varphi}^p\leq C\pt{\int_{\Omega\cap B_{2\delta}(x_j)}\abs{x^Au}^{\frac{Np}{N-p}}}^{\frac{N-p}{N}}\to0\qquad\text{as }\delta\to0,
\]
by Hölder's inequality and \eqref{HS-type-ineq} with \(B=A\). Letting \(n\to\infty\), \(\delta\to0\) and \(\theta\to0\) in \eqref{eq:cutoff} we obtain \(S\nu_j^{p/q}\leq\tilde\mu(\set{x_j})\), which gives the first inequality in \eqref{eq:lions} because the measure \(\abs{x^A\nabla u}^p\D x\) has no atoms. The second one follows in the same way with \(\varphi=\psi_R\) and \(R\to\infty\).

From \eqref{eq:total}, \eqref{eq:lions} and \eqref{HS-type-ineq} for \(u\),
\[
  \pt{\int_\Omega\abs{x^Bu}^q}^{\frac pq}+\sum_j\nu_j^{\frac pq}+\nu_\infty^{\frac pq}\leq1=\int_\Omega\abs{x^Bu}^q+\sum_j\nu_j+\nu_\infty.
\]
Since \(p<q\), exactly one of the numbers \(\int_\Omega\abs{x^Bu}^q\), \(\nu_j\), \(\nu_\infty\) is equal to \(1\) and the others vanish. If \(\int_\Omega\abs{x^Bu}^q=1\), then \(\int_\Omega\abs{x^A\nabla u}^p\leq\tilde\mu(\overline\Omega)\leq S\) and \(u\) is an extremal. By the second part of \eqref{eq:norm} we have \(\nu_\infty\leq\frac12\), hence \(\nu_\infty=0\). Therefore it only remains to exclude the case \(u=0\), \(\tilde\nu=\delta_{x_0}\) with \(x_0=(y_0,z_0)\in\overline\Omega\).

If \(y_0=0\), then \(\liminf_{n\to\infty}\int_{\Omega\cap B_1((0,z_0))}\abs{x^Bu_n}^q\geq\tilde\nu(B_1(x_0))=1\), which contradicts the first part of \eqref{eq:norm}.

If \(y_{0,i}>0\) for some \(i<m\), let \(r\) and \(\tilde q\) be given by \cref{lem:subcritical} and let \(\varphi\in C_c^\infty(B_r(x_0))\) with \(\varphi=1\) in \(B_{r/2}(x_0)\). The sequence \(x^B\varphi u_n\) is bounded in \(L^{\tilde q}(\Omega)\), it vanishes outside \(B_r(x_0)\) and it converges to zero almost everywhere, hence \(\int_\Omega\abs{x^B\varphi u_n}^q\to0\) and \(\tilde\nu(B_{r/2}(x_0))=0\), a contradiction.

In the remaining case \(y_{0,j}>0\) for some \(j\in I_0\). Let \(0<r<y_{0,j}\) and let \(\varphi\in C_c^\infty(B_r(x_0))\) with \(0\leq\varphi\leq1\) and \(\varphi=1\) in a neighborhood of \(x_0\). By \cref{lem:critical} (\ref{lem:critical-b}) and the second inequality in \eqref{eq:cutoff}, in which the last term converges to zero because \(u=0\),
\[
  \pt{\frac{y_{0,j}-r}{y_{0,j}+r}}^{pa_j}S_{p,\hat A_j,\hat B_j}(\hat\Omega_j)\lim_{n\to\infty}\pt{\int_\Omega\abs{x^B\varphi u_n}^q}^{\frac pq}\leq\limsup_{n\to\infty}\int_\Omega\abs{x^A\nabla(\varphi u_n)}^p\leq(1+\theta)\tilde\mu(\overline\Omega)\leq(1+\theta)S,
\]
and the limit on the left-hand side is equal to \(1\) because \(\tilde\nu=\delta_{x_0}\). Letting \(\theta\to0\) and \(r\to0\) we obtain \(S_{p,\hat A_j,\hat B_j}(\hat\Omega_j)\leq S\), which contradicts \eqref{eq:strict}. \qed

\phantomsection
\subsection*{Proof of Corollary C}\label{sec:proof-C}

(\ref{cor:C-a}) If \(a_i>b_i\) for all \(i\), then \(I_0=\varnothing\), so there is nothing to check in \eqref{eq:strict} and \cref{thm:B} applies.

(\ref{cor:C-b}) If \(q<\frac{Np}{N-p}\), then \(a_1>b_1\) and (\ref{cor:C-a}) applies. If \(q=\frac{Np}{N-p}\), then \(A=B\) and \(I_0=\set{1}\), so \eqref{eq:strict} is the inequality \(S_{p,A,A}(\Omega)<S_p\), because \(S_{p,\hat A_1,\hat A_1}(\hat\Omega_1)=S_p\).

(\ref{cor:C-c}) Here \(q=\frac{2N}{N-2}>2\). If \(a_i\geq1\) for all \(i\), then \(S_{2,A,A}(\Omega)=S_2\) by \cref{prop-noext}. Suppose that \(a_i<1\) for some \(i\), let \(A'\) be the vector obtained from \(A\) by replacing with \(0\) the entries \(a_i\geq1\), and let \(\Omega'=\set{x\in\RR^N:\ x_i>0\text{ if }0<a_i<1}\). Applying \cref{thm:A} successively to each \(j\) with \(a_j\geq1\) we obtain \(S_{2,A,A}(\Omega)=S_{2,A',A'}(\Omega')\). Since \(\sum_{a_i<1}a_i(1-a_i)>0\) and \(N\geq4\), \cref{prop3} applied to \(A'\) in \(\Omega'\) gives \(S_{2,A',A'}(\Omega')<S_2\).

(\ref{cor:C-d}) The first assertion is contained in \cref{thm:A}. If \(k=1\), \(N\geq4\) and \(0<a_1<1\), then \(S_{2,A,A}(\Omega)<S_2\) by \cref{prop3}, and (\ref{cor:C-b}) applies. \qed

\subsection*{Declarations for the corrigendum}

\noindent\textbf{Funding.}
No funding was received for the corrigendum and addendum.

\noindent\textbf{Use of AI tools.}
Claude (Anthropic) was used to double check computations, to assist with drafting parts of the text, and to improve the clarity and presentation of the corrigendum and addendum.

\end{document}